\documentclass[11pt,eqno]{article}
\usepackage{}
\date{}
\usepackage{amsfonts}
\usepackage{bbm}
\usepackage{bm}
\usepackage{amsmath}
\usepackage{mathrsfs}
\usepackage{amssymb}
\usepackage{amsmath,color}
\usepackage{amsthm}
\usepackage{amstext}
\usepackage{amsopn}
\usepackage{texdraw}
\usepackage{graphicx}
\usepackage{multirow}
\usepackage{lscape}
\usepackage{float}
\usepackage[palatino,gill,courier]{altfont}

\usepackage{subfigure}
\newtheorem{theorem}{Theorem}
\newtheorem{lemma}{Lemma}

\newtheorem{definition}{Definition}
\theoremstyle{remark}
\newtheorem{remark}{Remark}
\numberwithin{equation}{section}

\newcommand{\Bom}{\partial\Omega}

\newcommand{\ds}{\displaystyle}

\newcommand{\R}{\mathbb{R}}

\newcommand{\innt}{\int\limits}

\begin{document}

\title{On the critical behavior of inhomogeneous exterior Robin problems with weighted nonlinearities}
\author{Hang Ding\footnote{e-mail:hding0527@163.com} \ \ \ \ Xiangkun Shao\footnote{Corresponding author, e-mail:xkshao@htu.edu.cn}\\
{\small School of Mathematics and Statistics, Henan Normal University, Xinxiang 453007, P.R.China}}
\date{}
\maketitle

\vskip 0.2cm \arraycolsep1.5pt
\newtheorem{Lemma}{Lemma}[section]
\newtheorem{Theorem}{Theorem}[section]
\newtheorem{Definition}{Definition}[section]
\newtheorem{Proposition}{Proposition}[section]
\newtheorem{Remark}{remark}[section]
\newtheorem{Corollary}{Corollary}[section]

\maketitle

\noindent
\begin{abstract}
This paper investigates the critical behavior of semilinear elliptic, heat, wave and damped wave equations with a common inhomogeneous Robin boundary condition and the weighted nonlinearity $|x|^m|u|^p$ in the $N$-dimensional exterior domain, where $m>-2$, $p>1$ and $N\geq2$. By employing the test function method with a suitable choice of test functions, we determine a unified Fujita-type critical exponent for the considered problems. Specifically, we show that the critical exponent is $\infty$ when $N=2$, and $\frac{N+m}{N-2}$ when $N\geq3$. Moreover, for $N\geq3$, we study the dependence of the critical exponent on the initial data for the heat, wave and damped wave problems. Namely, for the initial value $u_0$ satisfying $u_0(x)\geq\Theta|x|^\mu$ ($\Theta>0$, $\mu>2-N$), we prove that the critical exponent is $\infty$ when $\mu\geq0$, and $1-\frac{m+2}{\mu}$ when $2-N<\mu<0$. Our results generalize those of \cite{MR4658481,MR4081532} and answer the open question posed in \cite{MR4658481}.
\end{abstract}
\maketitle
\section{Introduction}
We investigate the critical behavior for the following semilinear exterior problems:
\begin{eqnarray}
&&\left\{\begin{array}{ll}
     \ds -\Delta u=|x|^mu^p,\ \ \ &x\in\Omega^c,\\
     \ds \frac{\partial u}{\partial\nu}+au=g(x),\ \ \ &x\in\partial\Omega,\\
     \ds u\geq0,
    \end{array}\right.\label{1.1}\\
&&\left\{\begin{array}{ll}
     \ds u_{t}-\Delta u=|x|^m|u|^p,\ \ \ &t>0,\ x\in\Omega^c,\\
     \ds u(0,x)=u_0(x),\ \ \ &x\in\Omega^c,\\
     \ds \frac{\partial u}{\partial\nu}+au=g(x),\ \ \ &t>0,\ x\in\partial\Omega,
    \end{array}\right.\label{1.2}\\
&&\left\{\begin{array}{ll}
     \ds u_{tt}-\Delta u=|x|^m|u|^p,\ \ \ &t>0,\ x\in\Omega^c,\\
     \ds u(0,x)=u_0(x),\ \ u_t(0,x)=u_1(x),\ \ \ &x\in\Omega^c,\\
     \ds \frac{\partial u}{\partial\nu}+au=g(x),\ \ \ &t>0,\ x\in\partial\Omega,
    \end{array}\right.\label{1.3}
\end{eqnarray}
and
\begin{align}\label{1.4}
 \left\{\begin{array}{ll}
     \ds u_{tt}-\Delta u+u_t=|x|^m|u|^p,\ \ \ &t>0,\ x\in\Omega^c,\\
     \ds u(0,x)=u_0(x),\ \ u_t(0,x)=u_1(x),\ \ \ &x\in\Omega^c,\\
     \ds \frac{\partial u}{\partial\nu}+au=g(x),&t>0,\ x\in\partial\Omega,
    \end{array}\right.
\end{align}
where $\Omega$ is the closed unit ball in $\mathbb{R}^N$ ($N\geq2$), $\Omega^c=\mathbb{R}^N\setminus\Omega$, $m>-2$, $p>1$, $a>0$, $\nu$ denotes the outward unit normal on $\partial\Omega$, $u_0,u_1\in L^1_{\rm loc}(\overline{\Omega^c})$, $g\in L^1(\partial\Omega)$ and $g\not\equiv0$. 

The study of critical exponents for semilinear partial differential equations has a long history. In 1966, Fujita \cite{MR214914} considered the Cauchy problem of the semilinear heat equation:
\begin{equation}\label{1.5}
\left\{\begin{split}
&u_t-\Delta u=u^p,&&t>0,~x\in\mathbb{R}^N,\\
&u(0,x)=u_0(x)\geq0,~~~&&x\in\R^N,
\end{split}
\right.
\end{equation}
and showed that
\begin{enumerate}
   \item[$(i)$] if $1<p<1+\frac{2}{N}$ and $u_0\geq0$, then \eqref{1.5} admits no global positive solutions;
   \item[$(ii)$] if $p>1+\frac{2}{N}$, then \eqref{1.5} has global positive solutions for some small $u_0$.
\end{enumerate}
The number $1+\frac{2}{N}$ is called the Fujita critical exponent. Not much later, Hayakawa \cite{MR338569}, Kobayashi et al. \cite{MR450783} and Weissler \cite{MR599472} proved that when $p=1+\frac{2}{N}$ and $u_0\geq0$, \eqref{1.5} has no global positive solutions.

For the Cauchy problem of the semilinear wave equation
\begin{equation}\label{1.6}
\left\{\begin{split}
&u_{tt}-\Delta u=|u|^p,&&t>0,~x\in\mathbb{R}^N,\\
&u(0,x)=u_0(x),\ \ u_t(0,x)=u_1(x),~~~&&x\in\R^N,
\end{split}
\right.
\end{equation}
the critical exponent is the positive root $p^*(N)$ of the quadratic equation $(N-1)p^2-(N+1)p-2=0$. This was established by Glassey \cite{MR631631,MR618199} for $N=2$, by John \cite{MR535704} for $N=3$, and by Sideris \cite{MR744303} and Georgiev et al. \cite{MR1481816} for $N\geq4$. Later, Schaeffer \cite{MR824205} and Yordanov and Zhang \cite{MR2195336} showed that the critical case $p=p^*(N)$ belongs to the blow-up category. In the presence of a weak damping term $u_t$ on the left-hand side of the first equation in \eqref{1.6}, Todorova and Yordanov \cite{MR1846744} proved that the critical exponent becomes $1+\frac{2}{N}$.

When the whole space is replaced by an exterior domain, the situation becomes more delicate. Bandle and Levine \cite{MR937878} studied \eqref{1.2} with $m=0$ under the homogeneous Dirichlet boundary condition:
\begin{equation}\label{1.7}
u(t,x)=0,\ \ \ t>0,\ x\in\partial\Omega.
\end{equation}
They proved that the considered problem admits no global positive solutions if $1<p<1+\frac{2}{N}$, and there are global positive solutions if $p>1+\frac{2}{N}$. Soon afterwards, Suzuki \cite{MR1425157} showed that when $p=1+\frac{2}{N}$ and $N\geq3$, the nonnegative nontrivial solutions blow up in finite time. For \eqref{1.3} with $m=0$ subject to the boundary condition \eqref{1.7}, the critical exponent has been proved to be $p^*(N)$ (see \cite{MR2450167,MR2584618,MR3842871,MR2897449,MR2888248,MR2729246}). For \eqref{1.4} with $m=0$ subject to the boundary condition \eqref{1.7}, the research on the critical exponent can be found in \cite{MR3648022,MR2046317,MR3610727,MR2504456}.

In \cite{MR1794762}, Bandle et al. investigated \eqref{1.2} with $N\geq3$ and $m=0$ under the inhomogeneous Dirichlet boundary condition
\begin{equation}\label{1.8}
u(t,x)=g(x),\ \ \ t>0,\ x\in\partial\Omega
\end{equation}
or the inhomogeneous Neumann boundary condition
\begin{equation}\label{1.9}
\frac{\partial u}{\partial\nu}=g(x),\ \ \ t>0,\ x\in\partial\Omega.
\end{equation}
They obtained the following results:
\begin{enumerate}
   \item[$(i)$] if $1<p<\frac{N}{N-2}$ and $\int_{\partial\Omega}g(x)d\sigma>0$, then the considered problems admit no global solutions;
   \item[$(ii)$] if $p>\frac{N}{N-2}$, then the considered problems have global solutions for some $u_0$ and $g$.
\end{enumerate}
Later, Jleli and Samet \cite{MR3886619} studied \eqref{1.2} with $N=2$ and $m=0$ under the boundary condition \eqref{1.8}, and proved that the considered problem admits no global solutions for $p>1$, $u_0\geq0$ and $g\geq0$. Moreover, they also considered \eqref{1.3} and \eqref{1.4} with $N\geq2$ and $m=0$ under the boundary condition \eqref{1.8}, and showed that the critical exponent is $\infty$ when $N=2$, and $\frac{N}{N-2}$ when $N\geq3$.
It is worth mentioning that Zhang \cite{MR1830420} considered \eqref{1.1} and \eqref{1.2} with $N\geq3$ and $m>-2$ under the boundary condition \eqref{1.8} or \eqref{1.9}, and proved that $\frac{N+m}{N-2}$ is a critical exponent. It is shown that $\frac{N+m}{N-2}$ is still a critical exponent of \eqref{1.3} with $N\geq3$ and $m>-2$ under the boundary condition \eqref{1.9}.

Recently, Ikeda et al. \cite{MR4081532} considered \eqref{1.1}-\eqref{1.4} with $m=0$, and proved that
\begin{enumerate}
   \item[$(i)$] if $N=2$, $p>1$ and $\int_{\partial\Omega}g(x)d\sigma>0$, then \eqref{1.1} admits no positive solution, and \eqref{1.2}-\eqref{1.4} admit no global weak solutions;
   \item[$(ii)$] if $N\geq3$, $1<p<\frac{N}{N-2}$ and $\int_{\partial\Omega}g(x)d\sigma>0$, then \eqref{1.1} admits no positive solution, and \eqref{1.2}-\eqref{1.4} admit no global weak solutions;
   \item[$(iii)$] if $N\geq3$ and $p>\frac{N}{N-2}$, then \eqref{1.1} has positive solutions for some $g>0$, and \eqref{1.2}-\eqref{1.4} have global positive solutions for some $g>0$.
\end{enumerate}
Moreover, for \eqref{1.2}-\eqref{1.4} with $m=0$, they studied the dependence of the critical exponent on the initial data when $N\geq3$. Specifically, under the assumption
\begin{equation}\label{1.10}
u_0(x)\geq\Theta|x|^\mu,
\end{equation}
where $\Theta>0$ and $\mu>2-N$ are constants, they obtained the following results:
\begin{enumerate}
   \item[$(i)$] if $\mu\geq0$ and $g\geq0$, then for any $p>1$, the considered problems admit no global weak solutions;
   \item[$(ii)$] if $2-N<\mu<0$, $1<p<1-\frac{2}{\mu}$ and $g\geq0$, then the considered problems admit no global weak solutions;
   \item[$(iii)$] if $2-N<\mu<0$ and $p>1-\frac{2}{\mu}$, then the considered problems have global positive solutions for some $g>0$.
\end{enumerate}

Subsequently, Borikhanov and Torebek \cite{MR4658481} extended the results in \cite{MR4081532} by studying the critical cases. More concretely, they showed that
\begin{enumerate}
   \item[$(i)$] if $N\geq3$, $p=\frac{N}{N-2}$ and $\int_{\partial\Omega}g(x)d\sigma>0$, then \eqref{1.1} admits no positive solution, and \eqref{1.2}-\eqref{1.4} admit no global weak solutions (see \cite[Theorem 2.5]{MR4658481});
   \item[$(ii)$] if $N\geq3$, $g\geq0$, $u_0$ satisfies \eqref{1.10}, $2-N<\mu<0$ for $N=3,4$, $2-N<\mu<4-N$ for $N\geq5$, and $p=1-\frac{2}{\mu}$, then \eqref{1.2}-\eqref{1.4} admit no global weak solutions (see \cite[Theorem 2.7]{MR4658481}).
\end{enumerate}
They also posed an open question concerning \cite[Theorem 2.7]{MR4658481} in \cite[Remark 2.8(d)]{MR4658481}: ``\emph{In Theorem 2.7, we have imposed the restriction from above on $\mu$ for $N\geq5$. The method that we use for the proof is not able to remove this restriction. Therefore, we do not know what will happen if $p=1-\frac{2}{\mu}$ with $4-N\leq\mu<0$ and $N\geq5$. This question remains open}''.

We note that in the proof of Theorem 2.7$(i)$ in \cite{MR4658481}, the authors choose (see \cite[Page 19, line -10]{MR4658481})
\begin{equation*}
0<j<\min\left\{1-\frac{N}{\mu},\frac{4-N-\mu}{2}\right\}
\end{equation*}
to ensure (see \cite[Page 19, line -8]{MR4658481})
\begin{equation}\label{1.11}
\frac{j\mu-\mu+N}{2}<0,\ \ \ \ \ \ \frac{2j+\mu+N-4}{2}<0,
\end{equation}
where they assumed that $2-N<\mu<0$ for $N=3,4$, and $2-N<\mu<4-N$ for $N\geq5$. However, in fact, since $\mu<0$, the range of $j$ ensuring that \eqref{1.11} holds should be
\begin{equation*}
1-\frac{N}{\mu}<j<\frac{4-N-\mu}{2},
\end{equation*}
but such a $j$ does not exist (since $1-\frac{N}{\mu}<\frac{4-N-\mu}{2}\Leftrightarrow\mu<-N$). This makes the contradiction argument in the proof of Theorem 2.7$(i)$ in \cite{MR4658481} fail to close. Similar issues also occur in the proofs of $(ii)$ and $(iii)$ of Theorem 2.7 in \cite{MR4658481}. Therefore, Theorem 2.7 in \cite{MR4658481} has not been rigorously proved.


Motivated by the above works, we investigate the critical behavior for \eqref{1.1}-\eqref{1.4} in this paper. By applying the test function method with a suitable choice of test functions, we discuss the cases $N=2$ and $N\geq3$ separately. For $N=2$ and any $p>1$, we show that \eqref{1.1} admits no positive weak solutions, and \eqref{1.2}-\eqref{1.4} admit no global weak solutions. For $N\geq3$, the critical exponent is shown to be $\frac{N+m}{N-2}$. Specifically, when $1<p\leq\frac{N+m}{N-2}$, we prove that \eqref{1.1} admits no positive weak solutions, and \eqref{1.2}-\eqref{1.4} admit no global weak solutions; when $p>\frac{N+m}{N-2}$, we show that \eqref{1.1} has positive solutions, and \eqref{1.2}-\eqref{1.4} have global positive solutions. Moreover, for \eqref{1.2}-\eqref{1.4}, we study the dependence of the critical exponent on the initial value when $N\geq3$. Let the initial value $u_0$ satisfy \eqref{1.10}. If $\mu\geq0$, then for any $p>1$, we show that \eqref{1.2}-\eqref{1.4} admit no global weak solutions. If $2-N<\mu<0$, then we prove that the critical exponent becomes $1-\frac{m+2}{\mu}$, and that \eqref{1.2}-\eqref{1.4} have no global weak solutions for $1<p<1-\frac{m+2}{\mu}$ but have global positive solutions for $p>1-\frac{m+2}{\mu}$. In particular, when $p=1-\frac{m+2}{\mu}$, we show that there exists an initial value $u_0$ satisfying \eqref{1.10} with sufficiently small $\Theta$ such that \eqref{1.2}-\eqref{1.4} admit global positive solutions, while \eqref{1.2}-\eqref{1.4} admit no global weak solutions for any initial value $u_0$ satisfying \eqref{1.10} with sufficiently large $\Theta$.

The above results not only generalize the results in the existing literature (see \cite{MR4658481,MR4081532}) to the weighted case, but also show that the critical exponent indeed depends on the weight exponent $m$, indicating that the weighted term $|x|^m$ has an essential influence on the critical behavior. It should be pointed out that, when studying the dependence of the critical exponent on the initial value, our results cannot be obtained by a simple generalization of existing methods. The key difficulty is that the presence of the weighted term makes the construction of test functions and the estimation methods in \cite{MR4081532} no longer applicable. To this end, we reconstruct the test functions and adopt delicate estimation techniques to characterize the dependence of the critical exponent on the initial value for \eqref{1.2}-\eqref{1.4} when $N\geq3$.

The remainder of this paper is organized as follows. In Section 2, we present the main results, which encompass the nonexistence result for $N=2$ (Theorem \ref{dingliyi}), the critical behavior for $N\geq3$ (Theorems \ref{dinglier} and \ref{dinglilinjie}), and the dependence of the critical exponent on the initial value (Theorems \ref{dingliwu}--\ref{dingliba}). Due to the different test functions employed in the proofs, the detailed proofs are distributed across several sections. Specifically, Section 3 is devoted to the proofs of Theorems \ref{dingliyi} and \ref{dinglier}, while Section 4 contains the proof of Theorem \ref{dinglilinjie}. Finally, the proofs of Theorems \ref{dingliwu}--\ref{dingliba} are provided in Section 5.

\section{Main results}
In this section, we will present the main results of this paper. Before stating the main results, we first give, separately, the definition of a positive weak solution to \eqref{1.1} and the definition of a global weak solution to each of \eqref{1.2}, \eqref{1.3} and \eqref{1.4}. Throughout this paper, we let $d\sigma$ be the surface measure on $\partial\Omega$, and use $C(\cdots)$ to denote positive constants depending on the quantities appearing in the parenthesis.
\begin{definition}\label{weak solution1}
Let $g\in L^1(\partial\Omega)$. We say that $u\in L^p_{\rm loc}(\overline{\Omega^c})$ is a positive weak solution to \eqref{1.1}, if
\begin{equation}\label{2.1}
-\innt_{\Omega^c}u\Delta\psi dx=\innt_{\partial\Omega}g\psi d\sigma+\innt_{\Omega^c}|x|^mu^p\psi dx
\end{equation}
holds for all $\psi\in C^2(\overline{\Omega^c})$ satisfying the following properties: $(i)$ there exists $R>1$ such that $\psi(x)\equiv0$ for $|x|\geq R$; $(ii)$ $\frac{\partial}{\partial\nu}\psi(x)+a\psi(x)=0$ for $x\in\partial\Omega$; $(iii)$ $\Delta\psi\in C(\overline{\Omega^c})$.
\end{definition}

\begin{definition}\label{weak solution2}
Let $g\in L^1(\partial\Omega)$ and $u_0\in L^1_{\rm loc}(\overline{\Omega^c})$. We say that $u\in L^p_{\rm loc}([0,\infty)\times\overline{\Omega^c})$ is a global weak solution to \eqref{1.2}, if
\begin{equation}\label{2.2}
\begin{split}
&~-\innt_{(0,\infty)\times\Omega^c}u\psi_tdxdt-\innt_{(0,\infty)\times\Omega^c}u\Delta\psi dxdt\\
=&~\innt_{(0,\infty)\times\partial\Omega}g\psi d\sigma dt+\innt_{(0,\infty)\times\Omega^c}|x|^m|u|^p\psi dxdt+\innt_{\Omega^c}u_0(x)\psi(0,x)dx
\end{split}\end{equation}
holds for all $\psi\in C^{1,2}_{t,x}((0,\infty)\times\Omega^c)\cap C([0,\infty)\times\overline{\Omega^c})$ satisfying the following properties: $(i)$ there exists $R>1$ such that $\psi(\cdot,x)\equiv0$ for $|x|\geq R$; $(ii)$ there exists $T>0$ such that $\psi(t,\cdot)\equiv0$ for $t\geq T$; $(iii)$ $\frac{\partial}{\partial\nu}\psi(t,x)+a\psi(t,x)=0$ for $(t,x)\in(0,\infty)\times\partial\Omega$; $(iv)$ $\psi_t,\Delta\psi\in C([0,\infty)\times\overline{\Omega^c})$.
\end{definition}

\begin{definition}\label{weak solution3}
Let $g\in L^1(\partial\Omega)$ and $u_0,u_1\in L^1_{\rm loc}(\overline{\Omega^c})$. We say that $u\in L^p_{\rm loc}([0,\infty)\times\overline{\Omega^c})$ is a global weak solution to \eqref{1.3}, if
\begin{equation}\label{2.3}
\begin{split}
&~\innt_{(0,\infty)\times\Omega^c}u\psi_{tt}dxdt-\innt_{(0,\infty)\times\Omega^c}u\Delta\psi dxdt\\
=&~\innt_{(0,\infty)\times\partial\Omega}g\psi d\sigma dt+\innt_{(0,\infty)\times\Omega^c}|x|^m|u|^p\psi dxdt+\innt_{\Omega^c}u_1(x)\psi(0,x)dx-\innt_{\Omega^c}u_0(x)\psi_t(0,x)dx
\end{split}\end{equation}
holds for all $\psi\in C^2((0,\infty)\times\Omega^c)\cap C([0,\infty)\times\overline{\Omega^c})$ satisfying the following properties: $(i)$ there exists $R>1$ such that $\psi(\cdot,x)\equiv0$ for $|x|\geq R$; $(ii)$ there exists $T>0$ such that $\psi(t,\cdot)\equiv0$ for $t\geq T$; $(iii)$ $\frac{\partial}{\partial\nu}\psi(t,x)+a\psi(t,x)=0$ for $(t,x)\in(0,\infty)\times\partial\Omega$; $(iv)$ $\psi_{tt},\Delta\psi\in C([0,\infty)\times\overline{\Omega^c})$, $\psi_t(0,\cdot)\in C(\overline{\Omega^c})$.
\end{definition}

\begin{definition}\label{weak solution4}
Let $g\in L^1(\partial\Omega)$ and $u_0,u_1\in L^1_{\rm loc}(\overline{\Omega^c})$. We say that $u\in L^p_{\rm loc}([0,\infty)\times\overline{\Omega^c})$ is a global weak solution to \eqref{1.4}, if
\begin{equation}\label{2.4}
\begin{split}
&\innt_{(0,\infty)\times\Omega^c}u\psi_{tt}dxdt-\innt_{(0,\infty)\times\Omega^c}u\psi_{t}dxdt-\innt_{(0,\infty)\times\Omega^c}u\Delta\psi dxdt\\
=&\innt_{(0,\infty)\times\partial\Omega}g\psi d\sigma dt+\!\innt_{(0,\infty)\times\Omega^c}\!|x|^m|u|^p\psi dxdt
+\innt_{\Omega^c}(u_0(x)+u_1(x))\psi(0,x)dx-\!\innt_{\Omega^c}u_0(x)\psi_t(0,x)dx
\end{split}\end{equation}
holds for all $\psi\in C^2((0,\infty)\times\Omega^c)\cap C([0,\infty)\times\overline{\Omega^c})$ satisfying the following properties: $(i)$ there exists $R>1$ such that $\psi(\cdot,x)\equiv0$ for $|x|\geq R$; $(ii)$ there exists $T>0$ such that $\psi(t,\cdot)\equiv0$ for $t\geq T$; $(iii)$ $\frac{\partial}{\partial\nu}\psi(t,x)+a\psi(t,x)=0$ for $(t,x)\in(0,\infty)\times\partial\Omega$; $(iv)$ $\psi_t,\psi_{tt},\Delta\psi\in C([0,\infty)\times\overline{\Omega^c})$.
\end{definition}

Next, we present the main results. For the case $N=2$ and $p>1$, we have the following nonexistence results.
\begin{theorem}\label{dingliyi}
Let $g\in L^1(\partial\Omega)$, $u_0,u_1\in L^1_{\rm loc}(\overline{\Omega^c})$, $u_0,u_1\geq0$ and $N=2$. If $m>-2$, $p>1$ and
$\int_{\partial\Omega}g(x)d\sigma>0$, then problem \eqref{1.1} has no positive weak solution, and problems \eqref{1.2}, \eqref{1.3} and \eqref{1.4} possess no global weak solutions.
\end{theorem}

The following theorem shows that for $N\geq3$, the critical exponent of \eqref{1.1}-\eqref{1.4} is $\frac{N+m}{N-2}$.
\begin{theorem}\label{dinglier}
Let $N\geq3$ and $m>-2$. The following conclusions hold:
\begin{enumerate}
   \item[$(i)$] Suppose that $g\in L^1(\partial\Omega)$, $u_0,u_1\in L^1_{\rm loc}(\overline{\Omega^c})$ and $u_0,u_1\geq0$. If
    \begin{equation}\label{2.6}
    1<p<\frac{N+m}{N-2}\ \ \ \hbox{and}\ \ \ \innt_{\partial\Omega}g(x)d\sigma>0,
    \end{equation}
    then problem \eqref{1.1} has no positive weak solution, and problems \eqref{1.2}, \eqref{1.3} and \eqref{1.4} possess no global weak solutions.
   \item[$(ii)$] If $p>\frac{N+m}{N-2}$, then problem \eqref{1.1} has positive solutions for some $g>0$, and problems \eqref{1.2}, \eqref{1.3} and \eqref{1.4} have global positive solutions for some $g>0$ and $u_0,u_1\in L^1_{\rm loc}(\overline{\Omega^c})$.
\end{enumerate}
\end{theorem}
\begin{remark}
When $m=0$, the critical exponents obtained in Theorems \ref{dingliyi} and \ref{dinglier} coincide with those obtained in \cite[Theorems 1.1, 1.2, 1.3 and 1.4]{MR4081532}.
\end{remark}

For the case $N\geq3$ and $p=\frac{N+m}{N-2}$, we have the following nonexistence results.
\begin{theorem}\label{dinglilinjie}
Let $g\in L^1(\partial\Omega)$, $u_0,u_1\in L^1_{\rm loc}(\overline{\Omega^c})$, $u_0,u_1\geq0$, $N\geq3$ and $m>-2$. If
\begin{equation}\label{2.12}
p=\frac{N+m}{N-2}\ \ \ \hbox{and}\ \ \ \innt_{\partial\Omega}g(x)d\sigma>0,
\end{equation}
then problem \eqref{1.1} has no positive weak solution, and problems \eqref{1.2}, \eqref{1.3} and \eqref{1.4} possess no global weak solutions.
\end{theorem}

The next three theorems concern the dependence of the critical exponent on the initial data.
\begin{theorem}\label{dingliwu}
Let $g\in L^1(\partial\Omega)$, $g\geq0$, $u_0,u_1\in L^1_{\rm loc}(\overline{\Omega^c})$, $u_0,u_1\geq0$, $N\geq3$ and $m>-2$. If
\begin{equation}\label{2.8}
u_0(x)\geq\Theta|x|^\mu,\ \ \ x\in\Omega^c,
\end{equation}
where $\Theta>0$ and $\mu\geq0$ are certain constants independent of $x$, then for $p>1$, problems \eqref{1.2}, \eqref{1.3} and \eqref{1.4} possess no global weak solutions.
\end{theorem}

\begin{theorem}\label{dingliliu}
Let $N\geq3$, $m>-2$ and $2-N<\mu<0$, where $\mu$ is the exponent appearing in \eqref{2.8}. The following conclusions hold:
\begin{enumerate}
   \item[$(i)$] Suppose that $g\in L^1(\partial\Omega)$, $g\geq0$, $u_0,u_1\in L^1_{\rm loc}(\overline{\Omega^c})$, $u_0,u_1\geq0$ and \eqref{2.8} holds. If $1<p<1-\frac{m+2}{\mu}$, then problems \eqref{1.2}, \eqref{1.3} and \eqref{1.4} possess no global weak solutions.
   \item[$(ii)$] If $p\geq1-\frac{m+2}{\mu}$, then problems \eqref{1.2}, \eqref{1.3} and \eqref{1.4} have global positive solutions for some $g>0$ and $u_0,u_1\in L^1_{\rm loc}(\overline{\Omega^c})$, where $u_0$ satisfies \eqref{2.8} for
       \begin{equation}\label{2.13}
       0<\Theta\leq\left[\frac{m+2}{p-1}\left(N-\frac{m+2p}{p-1}\right)\right]^{\frac{1}{p-1}}.
       \end{equation}
\end{enumerate}
\end{theorem}
\begin{remark}
For the case $\mu\leq2-N$, we have $1-\frac{m+2}{\mu}\leq\frac{N+m}{N-2}$. Consequently, the results in Theorem \ref{dingliliu}$(i)$ follows immediately from the nonexistence results established in Theorem \ref{dinglier}.
\end{remark}

\begin{theorem}\label{dingliba}
Let $N\geq3$, $m>-2$ and $2-N<\mu<0$, where $\mu$ is the exponent appearing in \eqref{2.8}. Suppose that $g\in L^1(\partial\Omega)$, $g\geq0$, $u_0,u_1\in L^1_{\rm loc}(\overline{\Omega^c})$, $u_0,u_1\geq0$ and $p=1-\frac{m+2}{\mu}$.
The following conclusions hold:
\begin{enumerate}
   \item[$(i)$] If \eqref{2.8} holds for
       \begin{equation}\label{2.15}
       \Theta>\mathcal{K}_1\left(2^{N+\frac{m\mu}{m+2}}K_2+K_5\right),
       \end{equation}
   then problem \eqref{1.2} possesses no global weak solution, where $K_2,K_5>0$ are constants defined in Lemma \ref{yinlishiqi} below and $\mathcal{K}_1=\frac{a(p-1)(\mu+N)}{p\omega_N(N-2)}\left(\frac{p}{2}\right)^{-\frac{1}{p-1}}$.
   Here, $\omega_N$ is the surface area of the unit sphere.
   \item[$(ii)$] If \eqref{2.8} holds for
       \begin{equation}\label{2.16}
       \Theta>\mathcal{K}_2\left(2^{N+\frac{m\mu}{m+2}}K_4+K_5\right),
       \end{equation}
   then problem \eqref{1.3} possesses no global weak solution, where $K_4,K_5>0$ are constants defined in Lemma \ref{yinlishiqi} below and $\mathcal{K}_2=\frac{a(p-1)(\mu+N)}{\alpha p\omega_N(N-2)}\left(\frac{p}{2}\right)^{-\frac{1}{p-1}}$.
   \item[$(iii)$] If \eqref{2.8} holds for
       \begin{equation}\label{2.17}
       \Theta>\mathcal{K}_3\left(2^{N+\frac{m\mu}{m+2}}K_2+K_5\right),
       \end{equation}
   then problem \eqref{1.4} possesses no global weak solution, where $K_2,K_5>0$ are constants defined in Lemma \ref{yinlishiqi} below and $\mathcal{K}_3=\frac{a(p-1)(\mu+N)}{p\omega_N(N-2)}\left(\frac{p}{3}\right)^{-\frac{1}{p-1}}$.
\end{enumerate}
\end{theorem}
\begin{remark}\label{remark11}
When $m=0$, problems \eqref{1.1}-\eqref{1.4} reduce to the models considered in \cite{MR4658481,MR4081532}. For the critical case $p=1-\frac{2}{\mu}$, \cite[Theorem 2.7]{MR4658481} claims that, for any initial value $u_0$ satisfying \eqref{2.8}, problems \eqref{1.2}-\eqref{1.4} admit no global weak solutions, where the parameters $\Theta$ and $\mu$ in \eqref{2.8} satisfy $\Theta>0$, $2-N<\mu<0$ for $N=3,4$ and $2-N<\mu<4-N$ for $N\geq5$. However, as pointed out in Section 1, Theorem 2.7 in \cite{MR4658481} has not been rigorously proved. In fact, according to our results (see Theorem \ref{dingliliu}$(ii)$ and Theorem \ref{dingliba}), in the critical case $p=1-\frac{2}{\mu}$, when $\Theta$ satisfies \eqref{2.13}, there exists an initial value $u_0$ satisfying \eqref{2.8} such that problems \eqref{1.2}-\eqref{1.4} admit global positive solutions. On the other hand, when $\Theta$ satisfies the conditions in Theorem \ref{dingliba}, problems \eqref{1.2}-\eqref{1.4} admit no global weak solutions for any initial value $u_0$ satisfying \eqref{2.8}. These results not only correct the conclusion of \cite[Theorem 2.7]{MR4658481}, but also answer the open question posed in \cite[Remark 2.8(d)]{MR4658481}.
\end{remark}

\section{Proofs of Theorems \ref{dingliyi} and \ref{dinglier}}
In this section, we will prove Theorems \ref{dingliyi} and \ref{dinglier}. Before that, we need some preliminaries.
\subsection{Preliminaries}
Given $T\in(0,\infty)$, we define
\begin{equation}\label{3.3}
\phi(t,x):=\eta(t)\xi(x),\ \ \ (t,x)\in[0,\infty)\times\overline{\Omega^c},
\end{equation}
where
\begin{equation}\label{3.4}
\begin{split}
&\eta(t)=\left\{
\begin{array}{ll}
\ds T^{-\alpha}(T-t)^\alpha, & \hbox{ if }0\leq t\leq T;\\
\ds0, & \hbox{ if }t\geq T,
\end{array}
\right.\ \ \ \ \ \ \alpha\gg1,\\
&\xi(x)=\Psi(x)\zeta^k\left(\frac{|x|^2}{T^{2q}}\right),\ \ \ x\in\overline{\Omega^c},\ q>0,\ k\gg1.
\end{split}\end{equation}
Here,
\begin{equation}\label{3.21}
\Psi(x)=
\left\{
\begin{array}{ll}
\ds \ln|x|+\frac{1}{a},\ & \hbox{ if }N=2;\\
\vspace{0.01in}\\
\ds \frac{N-2+a}{a}-|x|^{2-N},\ & \hbox{ if }N\geq3
\end{array}
\right.
\end{equation}
is a non-negative solution to the exterior problem:
\begin{align*}
 \left\{\begin{array}{ll}
     \ds  -\Delta\Psi=0,\ \ \ &x\in\Omega^c,\\
     \ds  \frac{\partial\Psi}{\partial\nu}+a\Psi=0,\ \ \ &x\in\Bom,
 \end{array}\right.
\end{align*}
and $\zeta\in C_0^\infty([0,\infty);\mathbb{R})$ is a function satisfying
\begin{equation}\label{3.2}
0\leq\zeta\leq1;\ \ \ \ \ \
\zeta(z)=\left\{
\begin{array}{ll}
\ds1, & \hbox{ if }0\leq z\leq1;\\
\ds0, & \hbox{ if }z\geq2.
\end{array}
\right.
\end{equation}

According to \cite[Lemma 2.1]{MR4081532}, we obtain the following lemma.
\begin{lemma}\label{yinliyi}
For sufficiently large $T$, the function $\phi(t,x)$ defined in \eqref{3.3} satisfies $\phi(t,x)\in C^2((0,\infty)$ $\times~\Omega^c)\cap C([0,\infty)\times\overline{\Omega^c})$ and the following properties: $(i)$ there exists $R>1$ such that $\phi(\cdot,x)\equiv0$ for $|x|\geq R$; $(ii)$ there exists $T>0$ such that $\phi(t,\cdot)\equiv0$ for $t\geq T$; $(iii)$ $\frac{\partial}{\partial\nu}\phi(t,x)+a\phi(t,x)=0$ for $(t,x)\in(0,\infty)\times\partial\Omega$; $(iv)$ $\phi_t,\phi_{tt},\Delta\phi\in C([0,\infty)\times\overline{\Omega^c})$.
\end{lemma}

In what follows, we let $Q:=[0,T]\times\Omega^c$ and $\Gamma:=[0,T]\times\partial\Omega$.
By \cite[Lemma 2.8]{MR4081532}, we have the following lemma.
\begin{lemma}\label{yinliba}
Let $g\in L^1(\partial\Omega)$ and $N\geq2$. For sufficiently large $T$, we have
$\int_\Gamma g\phi d\sigma dt=\frac{T}{\alpha+1}\int_{\partial\Omega}g(x)\Psi(x)d\sigma$.
\end{lemma}

\begin{lemma}\label{yinliwu}
Let $m>-2$, $p>1$ and $N\geq2$. For $0<T<\infty$, we have
\begin{equation}\label{3.11pie}
\begin{split}
&~\innt_Q|x|^{-\frac{m}{p-1}}\phi^{-\frac{1}{p-1}}|\phi_t|^{\frac{p}{p-1}}dxdt\\
\leq&~
\left\{
\begin{array}{ll}
\ds \frac{\alpha^{\frac{p}{p-1}}(p-1)}{\alpha(p-1)-1}T^{1-\frac{p}{p-1}+Nq}\innt_{T^{-q}<|y|<\sqrt{2}}\Psi(T^qy)dy, & \hbox{ if }m>0;\\
\ds \frac{2^{-\frac{m}{2(p-1)}}\alpha^{\frac{p}{p-1}}(p-1)}{\alpha(p-1)-1}T^{1-\frac{p+mq}{p-1}+Nq}\innt_{T^{-q}<|y|<\sqrt{2}}\Psi(T^qy)dy,\ & \hbox{ if }-2<m\leq0
\end{array}
\right.
\end{split}\end{equation}
and
\begin{equation}\label{3.12pie}
\begin{split}
&~\innt_Q|x|^{-\frac{m}{p-1}}\phi^{-\frac{1}{p-1}}|\phi_{tt}|^{\frac{p}{p-1}}dxdt\\
\leq&~
\left\{
\begin{array}{ll}
\ds \frac{[\alpha(\alpha-1)]^{\frac{p}{p-1}}(p-1)}{\alpha(p-1)-p-1}T^{1-\frac{2p}{p-1}+Nq}\innt_{T^{-q}<|y|<\sqrt{2}}\Psi(T^qy)dy, & \hbox{ if }m>0;\\
\ds \frac{2^{-\frac{m}{2(p-1)}}[\alpha(\alpha-1)]^{\frac{p}{p-1}}(p-1)}{\alpha(p-1)-p-1}T^{1-\frac{2p+mq}{p-1}+Nq}\innt_{T^{-q}<|y|<\sqrt{2}}\Psi(T^qy)dy,\ & \hbox{ if }-2<m\leq0.
\end{array}
\right.
\end{split}\end{equation}
\end{lemma}
\begin{proof}
First, we prove \eqref{3.11pie}. By \eqref{3.3}, we infer that
\begin{equation}\label{3.8}
\innt_Q|x|^{-\frac{m}{p-1}}\phi^{-\frac{1}{p-1}}|\phi_t|^{\frac{p}{p-1}}dxdt=\alpha^{\frac{p}{p-1}}T^{-\alpha}
\left(\innt_0^T(T-t)^{\alpha-\frac{p}{p-1}}dt\right)\left(\innt_{\Omega^c}|x|^{-\frac{m}{p-1}}\xi(x)dx\right).
\end{equation}
Clearly, we have
\begin{equation}\label{3.9}
\innt_0^T(T-t)^{\alpha-\frac{p}{p-1}}dt=\frac{p-1}{\alpha(p-1)-1}T^{\alpha+1-\frac{p}{p-1}}.
\end{equation}
Moreover, it follows from \eqref{3.4} and \eqref{3.2} that
\begin{equation}\label{3.10}
\begin{split}
\innt_{\Omega^c}|x|^{-\frac{m}{p-1}}\xi(x)dx
&=\innt_{\Omega^c}|x|^{-\frac{m}{p-1}}\Psi(x)\zeta^k\left(\frac{|x|^2}{T^{2q}}\right)dx\\
&=T^{Nq}\innt_{|y|>T^{-q}}T^{-\frac{mq}{p-1}}|y|^{-\frac{m}{p-1}}\Psi(T^qy)\zeta^k(|y|^2)dy\\
&=T^{Nq-\frac{mq}{p-1}}\innt_{T^{-q}<|y|<\sqrt{2}}|y|^{-\frac{m}{p-1}}\Psi(T^qy)\zeta^k(|y|^2)dy\\
&\leq\left\{
\begin{array}{ll}
\ds T^{Nq}\innt_{T^{-q}<|y|<\sqrt{2}}\Psi(T^qy)dy, & \hbox{ if }m>0;\\
\ds 2^{-\frac{m}{2(p-1)}}T^{Nq-\frac{mq}{p-1}}\innt_{T^{-q}<|y|<\sqrt{2}}\Psi(T^qy)dy,\ & \hbox{ if }-2<m\leq0.
\end{array}
\right.
\end{split}\end{equation}
Inserting \eqref{3.9} and \eqref{3.10} into \eqref{3.8}, we obtain \eqref{3.11pie}.

Second, we prove \eqref{3.12pie}. From \eqref{3.3}, one has
\begin{equation}\label{3.11}
\innt_Q|x|^{-\frac{m}{p-1}}\phi^{-\frac{1}{p-1}}|\phi_{tt}|^{\frac{p}{p-1}}dxdt
=[\alpha(\alpha-1)]^{\frac{p}{p-1}}T^{-\alpha}
\left(\innt_0^T(T-t)^{\alpha-\frac{2p}{p-1}}dt\right)\left(\innt_{\Omega^c}|x|^{-\frac{m}{p-1}}\xi(x)dx\right).
\end{equation}
It is obvious that
\begin{equation}\label{3.12}
\innt_0^T(T-t)^{\alpha-\frac{2p}{p-1}}dt=\frac{p-1}{\alpha(p-1)-p-1}T^{\alpha+1-\frac{2p}{p-1}}.
\end{equation}
Inserting \eqref{3.10} and \eqref{3.12} into \eqref{3.11}, we obtain \eqref{3.12pie}.
\end{proof}

\begin{lemma}\label{yinliqi}
Let $m>-2$, $p>1$ and $N\geq2$. For sufficiently large $T$, we have
\begin{equation*}
\innt_Q|x|^{-\frac{m}{p-1}}\phi^{-\frac{1}{p-1}}|\Delta\phi|^{\frac{p}{p-1}}dxdt\leq CE(T),
\end{equation*}
where $C>0$ is a constant independent of $T$ and
\begin{equation}\label{E}
\begin{split}
E(T)=&~T^{1+Nq-\frac{q(m+2p)}{p-1}}\innt_{1<|y|<\sqrt{2}}\Psi(T^qy)dy\\
&+~T^{1+Nq-\frac{q(m+p)}{p-1}}\innt_{1<|y|<\sqrt{2}}
\Psi^{-\frac{1}{p-1}}(T^qy)\left|\nabla\Psi(T^qy)\right|^{\frac{p}{p-1}}dy.
\end{split}\end{equation}
\end{lemma}
\begin{proof}
By \eqref{3.3}, one has
\begin{equation*}
\Delta\phi(t,x)=\eta(t)\left[\Psi(x)\Delta\left(\zeta^k\left(\frac{|x|^2}{T^{2q}}\right)\right)
+2\nabla\Psi(x)\cdot\nabla\left(\zeta^k\left(\frac{|x|^2}{T^{2q}}\right)\right)\right].
\end{equation*}
Then
\begin{equation}\label{3.13}
\begin{split}
&~|x|^{-\frac{m}{p-1}}\phi^{-\frac{1}{p-1}}(t,x)|\Delta\phi(t,x)|^{\frac{p}{p-1}}\\
\leq&~\eta(t)|x|^{-\frac{m}{p-1}}\xi^{-\frac{1}{p-1}}(x)\left[\Psi(x)\left|\Delta\left(\zeta^k\left(\frac{|x|^2}{T^{2q}}\right)\right)\right|
+2\left|\nabla\Psi(x)\cdot\nabla\left(\zeta^k\left(\frac{|x|^2}{T^{2q}}\right)\right)\right|\right]^{\frac{p}{p-1}}\\
\leq&~2^{\frac{p+1}{p-1}}\eta(t)|x|^{-\frac{m}{p-1}}\xi^{-\frac{1}{p-1}}(x)\left(\Psi^{\frac{p}{p-1}}(x)\left|\Delta\left(\zeta^k\left(\frac{|x|^2}{T^{2q}}\right)\right)\right|^{\frac{p}{p-1}}\right.\\
&\left.+~|\nabla\Psi(x)|^{\frac{p}{p-1}}\left|\nabla\left(\zeta^k\left(\frac{|x|^2}{T^{2q}}\right)\right)\right|^{\frac{p}{p-1}}\right)\\
=&:2^{\frac{p+1}{p-1}}\eta(t)(G_1(x)+G_2(x)),
\end{split}\end{equation}
where
\begin{equation*}\begin{split}
&G_1(x)=|x|^{-\frac{m}{p-1}}\Psi(x)\zeta^{-\frac{k}{p-1}}\left(\frac{|x|^2}{T^{2q}}\right)\left|\Delta\left(\zeta^k\left(\frac{|x|^2}{T^{2q}}\right)\right)\right|^{\frac{p}{p-1}},\\
&G_2(x)=|x|^{-\frac{m}{p-1}}\Psi^{-\frac{1}{p-1}}(x)|\nabla\Psi(x)|^{\frac{p}{p-1}}\zeta^{-\frac{k}{p-1}}\left(\frac{|x|^2}{T^{2q}}\right)\left|\nabla\left(\zeta^k\left(\frac{|x|^2}{T^{2q}}\right)\right)\right|^{\frac{p}{p-1}}.
\end{split}\end{equation*}
It is clear that
\begin{equation}\label{3.14}
\begin{split}
&G_1(x)=|x|^{-\frac{m}{p-1}}\Psi(x)\zeta^{k-\frac{2p}{p-1}}\left(\frac{|x|^2}{T^{2q}}\right)\mathcal{G}_1^{\frac{p}{p-1}}(x),\\
&G_2(x)=|x|^{-\frac{m}{p-1}}\Psi^{-\frac{1}{p-1}}(x)|\nabla\Psi(x)|^{\frac{p}{p-1}}\zeta^{k-\frac{p}{p-1}}\left(\frac{|x|^2}{T^{2q}}\right)\mathcal{G}_2^{\frac{p}{p-1}}(x),
\end{split}\end{equation}
where
\begin{equation*}
\mathcal{G}_1(x)=\left|k(k-1)\left[\nabla\left(\zeta\left(\frac{|x|^2}{T^{2q}}\right)\right)\right]^2+k\zeta\left(\frac{|x|^2}{T^{2q}}\right)\Delta\left(\zeta\left(\frac{|x|^2}{T^{2q}}\right)\right)\right|,\ \ \
\mathcal{G}_2(x)=k\left|\nabla\left(\zeta\left(\frac{|x|^2}{T^{2q}}\right)\right)\right|.
\end{equation*}
By \eqref{3.13}, we reach
\begin{equation}\label{3.15}
\begin{split}
\innt_Q|x|^{-\frac{m}{p-1}}\phi^{-\frac{1}{p-1}}|\Delta\phi|^{\frac{p}{p-1}}dxdt&\leq2^{\frac{p+1}{p-1}}\left(\innt_0^T\eta(t)dt\right)
\left(\innt_{\Omega^c}(G_1(x)+G_2(x))dx\right)\\
&=\frac{2^{\frac{p+1}{p-1}}T}{\alpha+1}\innt_{\Omega^c}(G_1(x)+G_2(x))dx.
\end{split}\end{equation}
According to \eqref{3.14} and \eqref{3.2}, we obtain, for sufficiently large $T$,
\begin{equation*}\begin{split}
\innt_{\Omega^c}G_1(x)dx
\leq&~C(m,p)T^{Nq-\frac{q(m+2p)}{p-1}}\\
&\times\!\innt_{1<|y|<\sqrt{2}}\Psi(T^qy)\zeta^{k-\frac{2p}{p-1}}(|y|^2)
\left[k(k-1)\!\left|\nabla\left(\zeta(|y|^2)\right)\right|^2+k\zeta(|y|^2)\!\left|\Delta\left(\zeta(|y|^2)\right)\right|\right]^{\frac{p}{p-1}}\!dy,
\end{split}\end{equation*}
and
\begin{equation*}\begin{split}
\innt_{\Omega^c}G_2(x)dx
\leq&~C(k,m,p)T^{Nq-\frac{q(m+p)}{p-1}}\\
&\times\innt_{1<|y|<\sqrt{2}}\!
\Psi^{-\frac{1}{p-1}}(T^qy)\left|\nabla\Psi(T^qy)\right|^{\frac{p}{p-1}}\zeta^{k-\frac{p}{p-1}}(|y|^2)
\left|\nabla\left(\zeta(|y|^2)\right)\right|^{\frac{p}{p-1}}dy.
\end{split}\end{equation*}
By the regularity of the function $\zeta$, we infer that
\begin{equation*}\begin{split}
&~\innt_{\Omega^c}(G_1(x)+G_2(x))dx\\
\leq&~C\left(T^{Nq-\frac{q(m+2p)}{p-1}}\innt_{1<|y|<\sqrt{2}}\Psi(T^qy)dy+T^{Nq-\frac{q(m+p)}{p-1}}\innt_{1<|y|<\sqrt{2}}
\Psi^{-\frac{1}{p-1}}(T^qy)\left|\nabla\Psi(T^qy)\right|^{\frac{p}{p-1}}dy\right),
\end{split}\end{equation*}
where $C>0$ is a constant independent of $T$. Inserting the above inequality into \eqref{3.15}, we obtain the desired estimate.
\end{proof}

Given $u\in L^p_{\rm loc}([0,\infty)\times\overline{\Omega^c})$, we let
\begin{equation}\label{3.16}
J(u)=\innt_Q|x|^m|u|^p\phi dxdt,\ \ \ \ \ \ m>-2,\ p>1.
\end{equation}

\begin{lemma}\label{yinlijiu}
Let $g\in L^1(\partial\Omega)$, $u_0\in L^1_{\rm loc}(\overline{\Omega^c})$ and $u_0\geq0$. If $u\in L^p_{\rm loc}([0,\infty)\times\overline{\Omega^c})$ is a global weak solution to \eqref{1.2}, then for sufficiently large $T$, we have
\begin{equation*}
\frac{T}{\alpha+1}\innt_{\partial\Omega}g(x)\Psi(x)d\sigma+J(u)\leq C[J(u)]^{\frac{1}{p}}E_1(T),
\end{equation*}
where $C>0$ is a constant independent of $T$ and
\begin{equation}\label{3.17}
E_1(T)=\!
\left\{
\begin{array}{ll}
\ds \!T^{\frac{(p-1)(1+Nq)}{p}-1}\!\left(\innt_{T^{-q}<|y|<\sqrt{2}}\Psi(T^qy)dy\right)^{\frac{p-1}{p}}+[E(T)]^{\frac{p-1}{p}},\ & \hbox{ if }m>0;\\
\ds \!T^{\frac{(p-1)(1+Nq)-mq}{p}-1}\!\left(\innt_{T^{-q}<|y|<\sqrt{2}}\Psi(T^qy)dy\right)^{\frac{p-1}{p}}\!+[E(T)]^{\frac{p-1}{p}},\ & \hbox{ if }-2<m\leq0.
\end{array}
\right.
\end{equation}
Here, $E(T)$ is defined in \eqref{E}.
\end{lemma}
\begin{proof}
In view of Definition \ref{weak solution2} and Lemma \ref{yinliyi}, one has, for sufficiently large $T$,
\begin{equation*}
\innt_\Gamma g\phi d\sigma dt+J(u)+\innt_{\Omega^c}u_0(x)\phi(0,x)dx\leq\innt_Q|u||\phi_t|dxdt+\innt_Q|u||\Delta\phi| dxdt.
\end{equation*}
Noting that $u_0(x)\geq0$, $\phi(0,x)\geq0$ and Lemma \ref{yinliba}, we reach
\begin{equation*}
\frac{T}{\alpha+1}\innt_{\partial\Omega}g(x)\Psi(x)d\sigma+J(u)\leq\innt_Q|u||\phi_t|dxdt+\innt_Q|u||\Delta\phi| dxdt.
\end{equation*}
Using H\"{o}lder's inequality, we obtain
\begin{equation*}\begin{split}
&~\frac{T}{\alpha+1}\innt_{\partial\Omega}g(x)\Psi(x)d\sigma+J(u)\\
\leq&~\innt_Q\left(|x|^{\frac{m}{p}}|u|\phi^{\frac{1}{p}}\right)\left(|x|^{-\frac{m}{p}}\phi^{-\frac{1}{p}}|\phi_t|\right)dxdt
+\innt_Q\left(|x|^{\frac{m}{p}}|u|\phi^{\frac{1}{p}}\right)\left(|x|^{-\frac{m}{p}}\phi^{-\frac{1}{p}}|\Delta\phi|\right)dxdt\\
\leq&~[J(u)]^{\frac{1}{p}}\left(\innt_Q|x|^{-\frac{m}{p-1}}\phi^{-\frac{1}{p-1}}|\phi_t|^{\frac{p}{p-1}}dxdt\right)^{\frac{p-1}{p}}
+[J(u)]^{\frac{1}{p}}\left(\innt_Q|x|^{-\frac{m}{p-1}}\phi^{-\frac{1}{p-1}}|\Delta\phi|^{\frac{p}{p-1}}dxdt\right)^{\frac{p-1}{p}}.
\end{split}\end{equation*}
Therefore, by Lemma \ref{yinliwu} and Lemma \ref{yinliqi}, we obtain the desired estimate.
\end{proof}

Similarly, by using Definitions \ref{weak solution3} and \ref{weak solution4}, and Lemmas \ref{yinliyi}-\ref{yinliqi}, we obtain the following two lemmas.
\begin{lemma}\label{yinlishi}
Let $g\in L^1(\partial\Omega)$, $u_0,u_1\in L^1_{\rm loc}(\overline{\Omega^c})$ and $u_0,u_1\geq0$. If $u\in L^p_{\rm loc}([0,\infty)\times\overline{\Omega^c})$ is a global weak solution to \eqref{1.3}, then for sufficiently large $T$, we have
\begin{equation*}
\frac{T}{\alpha+1}\innt_{\partial\Omega}g(x)\Psi(x)d\sigma+J(u)\leq C[J(u)]^{\frac{1}{p}}E_2(T),
\end{equation*}
where $C>0$ is a constant independent of $T$ and
\begin{equation}\label{3.18}
E_2(T)=\!
\left\{
\begin{array}{ll}
\ds \!T^{\frac{(p-1)(1+Nq)}{p}-2}\!\left(\innt_{T^{-q}<|y|<\sqrt{2}}\Psi(T^qy)dy\right)^{\frac{p-1}{p}}+[E(T)]^{\frac{p-1}{p}},\ & \hbox{ if }m>0;\\
\ds \!T^{\frac{(p-1)(1+Nq)-mq}{p}-2}\!\left(\innt_{T^{-q}<|y|<\sqrt{2}}\Psi(T^qy)dy\right)^{\frac{p-1}{p}}\!+[E(T)]^{\frac{p-1}{p}},\ & \hbox{ if }-2<m\leq0.
\end{array}
\right.
\end{equation}
Here, $E(T)$ is defined in \eqref{E}.
\end{lemma}

\begin{lemma}\label{yinlishiyi}
Let $g\in L^1(\partial\Omega)$, $u_0,u_1\in L^1_{\rm loc}(\overline{\Omega^c})$ and $u_0,u_1\geq0$. If $u\in L^p_{\rm loc}([0,\infty)\times\overline{\Omega^c})$ is a global weak solution to \eqref{1.4}, then for sufficiently large $T$, we have
\begin{equation*}
\frac{T}{\alpha+1}\innt_{\partial\Omega}g(x)\Psi(x)d\sigma+J(u)\leq C[J(u)]^{\frac{1}{p}}E_1(T),
\end{equation*}
where $C>0$ is a constant independent of $T$ and $E_1(T)$ is given in \eqref{3.17}.
\end{lemma}


\subsection{Proof of Theorem \ref{dingliyi}}
In this subsection, we prove Theorem \ref{dingliyi}. The proof is divided into three parts.

{\bf Part 1: Proofs of nonexistence of positive solutions to \eqref{1.1} and global weak solutions to \eqref{1.2}.}
Since every positive solution to \eqref{1.1} is also a global positive solution to \eqref{1.2}, it is sufficient to prove that \eqref{1.2} possesses no global weak solution. Arguing by contradiction, we assume that $u\in L^p_{\rm loc}([0,\infty)\times\overline{\Omega^c})$ is a global weak solution to \eqref{1.2}. Noting that $N=2$ and Lemma \ref{yinlijiu}, we obtain, for sufficiently large $T$,
\begin{equation}\label{4.1}
\frac{T}{\alpha+1}\innt_{\partial\Omega}g(x)\Psi(x)d\sigma+J(u)\leq C[J(u)]^{\frac{1}{p}}E_1(T),
\end{equation}
where
\begin{equation}\label{4.2}
E_1(T)=\Xi_1(T)+\Xi_2(T).
\end{equation}
Here,
\begin{equation*}
\Xi_1(T)=
\left\{
\begin{array}{ll}
\ds T^{\frac{(p-1)(1+2q)}{p}-1}\left(\innt_{T^{-q}<|y|<\sqrt{2}}\Psi(T^qy)dy\right)^{\frac{p-1}{p}},\ & \hbox{ if }m>0;\\
\ds T^{\frac{(p-1)(1+2q)-mq}{p}-1}\left(\innt_{T^{-q}<|y|<\sqrt{2}}\Psi(T^qy)dy\right)^{\frac{p-1}{p}},\ & \hbox{ if }-2<m\leq0
\end{array}
\right.
\end{equation*}
and
\begin{equation}\label{4.3}
\begin{split}
\Xi_2(T)=&\left(T^{1+2q-\frac{q(m+2p)}{p-1}}\innt_{1<|y|<\sqrt{2}}\Psi(T^qy)dy\right.\\
&\left.+~T^{1+2q-\frac{q(m+p)}{p-1}}\innt_{1<|y|<\sqrt{2}}
\Psi^{-\frac{1}{p-1}}(T^qy)\left|\nabla\Psi(T^qy)\right|^{\frac{p}{p-1}}dy\right)^{\frac{p-1}{p}}.
\end{split}\end{equation}
From \eqref{3.21}, we arrive at
\begin{equation}\label{4.5}
\frac{T}{\alpha+1}\innt_{\partial\Omega}g(x)\Psi(x)d\sigma=\mathcal{C}_1T,
\end{equation}
where $\mathcal{C}_1=\frac{1}{a(\alpha+1)}\int_{\partial\Omega}g(x)d\sigma>0$.

By \eqref{3.21}, we obtain
\begin{equation*}
\innt_{T^{-q}<|y|<\sqrt{2}}\Psi(T^qy)dy=\innt_{T^{-q}<|y|<\sqrt{2}}\left(q\ln T+\ln|y|+\frac{1}{a}\right)dy
\leq C(q,a)\ln T.
\end{equation*}
Therefore, one has
\begin{equation}\label{4.8}
\Xi_1(T)\leq
\left\{
\begin{array}{ll}
\ds C(p,q,a)T^{\frac{(p-1)(1+2q)}{p}-1}(\ln T)^{\frac{p-1}{p}},\ & \hbox{ if }m>0;\\
\ds C(p,q,a)T^{\frac{(p-1)(1+2q)-mq}{p}-1}(\ln T)^{\frac{p-1}{p}},\ & \hbox{ if }-2<m\leq0.
\end{array}
\right.
\end{equation}
Moreover, it follows from \eqref{3.21} that
\begin{equation*}\begin{split}
T^{1+2q-\frac{q(m+2p)}{p-1}}\innt_{1<|y|<\sqrt{2}}\Psi(T^qy)dy&\leq\left(\sqrt{2}-1\right)T^{1+2q-\frac{q(m+2p)}{p-1}}\left(q\ln T+\frac{1}{2}\ln2+\frac{1}{a}\right)\\
&\leq C(q,a)T^{1+2q-\frac{q(m+2p)}{p-1}}\ln T
\end{split}\end{equation*}
and
\begin{equation*}\begin{split}
&~T^{1+2q-\frac{q(m+p)}{p-1}}\innt_{1<|y|<\sqrt{2}}
\Psi^{-\frac{1}{p-1}}(T^qy)\left|\nabla\Psi(T^qy)\right|^{\frac{p}{p-1}}dy\\
=&~T^{1+2q-\frac{q(m+2p)}{p-1}}\innt_{1<|y|<\sqrt{2}}\left(q\ln T+\ln|y|+\frac{1}{a}\right)^{-\frac{1}{p-1}}|y|^{-\frac{p}{p-1}}dy\\
\leq&\left(\sqrt{2}-1\right)T^{1+2q-\frac{q(m+2p)}{p-1}}\left(q\ln T+\frac{1}{a}\right)^{-\frac{1}{p-1}}\\
\leq&~C(p,q,a)T^{1+2q-\frac{q(m+2p)}{p-1}}.
\end{split}\end{equation*}
Then we deduce that
\begin{equation}\label{4.9}
\Xi_2(T)\leq C(p,q,a)T^{\frac{(p-1)(1+2q)}{p}-\frac{q(m+2p)}{p}}(\ln T)^{\frac{p-1}{p}}.
\end{equation}
The combination of \eqref{4.2}, \eqref{4.8} and \eqref{4.9} yields
\begin{equation*}
E_1(T)\leq
\left\{
\begin{array}{ll}
\ds C(p,q,a)\left(T^{\frac{(p-1)(1+2q)}{p}-1}+T^{\frac{(p-1)(1+2q)}{p}-\frac{q(m+2p)}{p}}\right)(\ln T)^{\frac{p-1}{p}},\ & \hbox{ if }m>0;\\
\ds C(p,q,a)\left(T^{\frac{(p-1)(1+2q)-mq}{p}-1}+T^{\frac{(p-1)(1+2q)}{p}-\frac{q(m+2p)}{p}}\right)(\ln T)^{\frac{p-1}{p}},\ & \hbox{ if }-2<m\leq0.
\end{array}
\right.
\end{equation*}
Let
\begin{equation*}
q=
\left\{
\begin{array}{ll}
\ds \frac{p}{m+2p},\ & \hbox{ if }m>0;\\
\ds \frac{1}{2},\ & \hbox{ if }-2<m\leq0.
\end{array}
\right.
\end{equation*}
Then we have
\begin{equation*}
E_1(T)\leq
\left\{
\begin{array}{ll}
\ds C(p,q,a)T^{\frac{(p-1)(m+4p)}{p(m+2p)}-1}(\ln T)^{\frac{p-1}{p}},\ & \hbox{ if }m>0;\\
\ds C(p,q,a)T^{\frac{2p-4-m}{2p}}(\ln T)^{\frac{p-1}{p}},\ & \hbox{ if }-2<m\leq0,
\end{array}
\right.
\end{equation*}
which, together with \eqref{4.1} and \eqref{4.5}, implies
\begin{equation*}
\mathcal{C}_1T+J(u)\leq
\left\{
\begin{array}{ll}
\ds \mathcal{C}_2[J(u)]^{\frac{1}{p}}T^{\frac{(p-1)(m+4p)}{p(m+2p)}-1}(\ln T)^{\frac{p-1}{p}},\ & \hbox{ if }m>0;\\
\ds \mathcal{C}_2[J(u)]^{\frac{1}{p}}T^{\frac{2p-4-m}{2p}}(\ln T)^{\frac{p-1}{p}},\ & \hbox{ if }-2<m\leq0,
\end{array}
\right.
\end{equation*}
where $\mathcal{C}_2>0$ is a constant independent of $T$.
By Young's inequality, we reach
\begin{equation*}
\mathcal{C}_1T+J(u)\leq
\left\{
\begin{array}{ll}
\ds J(u)+\mathcal{C}'_2T^{\frac{m+4p}{m+2p}-\frac{p}{p-1}}\ln T,\ & \hbox{ if }m>0;\\
\ds J(u)+\mathcal{C}'_2T^{\frac{2p-4-m}{2(p-1)}}\ln T,\ & \hbox{ if }-2<m\leq0,
\end{array}
\right.
\end{equation*}
where $\mathcal{C}'_2>0$ is a constant independent of $T$. Then for sufficiently large $T$, we arrive at
\begin{equation}\label{4.10}
0<\frac{\mathcal{C}_1}{\mathcal{C}'_2}\leq
\left\{
\begin{array}{ll}
\ds T^{-\frac{p(m+2)}{(m+2p)(p-1)}}\ln T,\ & \hbox{ if }m>0;\\
\ds T^{-\frac{m+2}{2(p-1)}}\ln T,\ & \hbox{ if }-2<m\leq0.
\end{array}
\right.
\end{equation}
Letting $T\rightarrow\infty$ in \eqref{4.10}, one has $0<\frac{\mathcal{C}_1}{\mathcal{C}'_2}\leq0$ for $m>-2$, which is a contradiction.

{\bf Part 2: Proof of nonexistence of global weak solutions to \eqref{1.3}.} Arguing by contradiction, we assume that $u\in L^p_{\rm loc}([0,\infty)\times\overline{\Omega^c})$ is a global weak solution to \eqref{1.3}. Noting that $N=2$ and Lemma \ref{yinlishi}, we obtain, for sufficiently large $T$,
\begin{equation}\label{4.11}
\frac{T}{\alpha+1}\innt_{\partial\Omega}g(x)\Psi(x)d\sigma+J(u)\leq C[J(u)]^{\frac{1}{p}}E_2(T),
\end{equation}
where
\begin{equation}\label{4.12}
E_2(T)=\Xi'_1(T)+\Xi_2(T).
\end{equation}
Here, $\Xi_2(T)$ is given in \eqref{4.3} and
\begin{equation*}
\Xi'_1(T)=
\left\{
\begin{array}{ll}
\ds T^{\frac{(p-1)(1+2q)}{p}-2}\left(\innt_{T^{-q}<|y|<\sqrt{2}}\Psi(T^qy)dy\right)^{\frac{p-1}{p}},\ & \hbox{ if }m>0;\\
\ds T^{\frac{(p-1)(1+2q)-mq}{p}-2}\left(\innt_{T^{-q}<|y|<\sqrt{2}}\Psi(T^qy)dy\right)^{\frac{p-1}{p}},\ & \hbox{ if }-2<m\leq0.
\end{array}
\right.
\end{equation*}
Similar to \eqref{4.8}, we obtain
\begin{equation}\label{4.13}
\Xi'_1(T)\leq
\left\{
\begin{array}{ll}
\ds C(p,q,a)T^{\frac{(p-1)(1+2q)}{p}-2}(\ln T)^{\frac{p-1}{p}},\ & \hbox{ if }m>0;\\
\ds C(p,q,a)T^{\frac{(p-1)(1+2q)-mq}{p}-2}(\ln T)^{\frac{p-1}{p}},\ & \hbox{ if }-2<m\leq0.
\end{array}
\right.
\end{equation}
By \eqref{4.9}, \eqref{4.12} and \eqref{4.13}, we reach
\begin{equation*}
E_2(T)\leq
\left\{
\begin{array}{ll}
\ds C(p,q,a)\left(T^{\frac{(p-1)(1+2q)}{p}-2}+T^{\frac{(p-1)(1+2q)}{p}-\frac{q(m+2p)}{p}}\right)(\ln T)^{\frac{p-1}{p}},\ & \hbox{ if }m>0;\\
\ds C(p,q,a)\left(T^{\frac{(p-1)(1+2q)-mq}{p}-2}+T^{\frac{(p-1)(1+2q)}{p}-\frac{q(m+2p)}{p}}\right)(\ln T)^{\frac{p-1}{p}},\ & \hbox{ if }-2<m\leq0.
\end{array}
\right.
\end{equation*}
Let
\begin{equation*}
q=
\left\{
\begin{array}{ll}
\ds \frac{2p}{m+2p},\ & \hbox{ if }m>0;\\
\ds 1,\ & \hbox{ if }-2<m\leq0.
\end{array}
\right.
\end{equation*}
Then we derive
\begin{equation*}
E_2(T)\leq
\left\{
\begin{array}{ll}
\ds C(p,q,a)T^{\frac{(p-1)(m+6p)}{p(m+2p)}-2}(\ln T)^{\frac{p-1}{p}},\ & \hbox{ if }m>0;\\
\ds C(p,q,a)T^{\frac{p-3-m}{p}}(\ln T)^{\frac{p-1}{p}},\ & \hbox{ if }-2<m\leq0,
\end{array}
\right.
\end{equation*}
which, along with \eqref{4.11} and \eqref{4.5}, yields
\begin{equation*}
\mathcal{C}_1T+J(u)
\leq
\left\{
\begin{array}{ll}
\ds \mathcal{C}_3[J(u)]^{\frac{1}{p}}T^{\frac{(p-1)(m+6p)}{p(m+2p)}-2}(\ln T)^{\frac{p-1}{p}},\ & \hbox{ if }m>0;\\
\ds \mathcal{C}_3[J(u)]^{\frac{1}{p}}T^{\frac{p-3-m}{p}}(\ln T)^{\frac{p-1}{p}},\ & \hbox{ if }-2<m\leq0,
\end{array}
\right.
\end{equation*}
where $\mathcal{C}_3>0$ is a constant independent of $T$.
By Young's inequality, we have
\begin{equation*}
\mathcal{C}_1T+J(u)
\leq
\left\{
\begin{array}{ll}
\ds J(u)+\mathcal{C}'_3T^{\frac{m+6p}{m+2p}-\frac{2p}{p-1}}\ln T,\ & \hbox{ if }m>0;\\
\ds J(u)+\mathcal{C}'_3T^{\frac{p-3-m}{p-1}}\ln T,\ & \hbox{ if }-2<m\leq0,
\end{array}
\right.
\end{equation*}
where $\mathcal{C}'_3>0$ is a constant independent of $T$. Then for sufficiently large $T$, we arrive at
\begin{equation}\label{4.14}
0<\frac{\mathcal{C}_1}{\mathcal{C}'_3}\leq
\left\{
\begin{array}{ll}
\ds T^{-\frac{2p(m+2)}{(m+2p)(p-1)}}\ln T,\ & \hbox{ if }m>0;\\
\ds T^{-\frac{m+2}{p-1}}\ln T,\ & \hbox{ if }-2<m\leq0.
\end{array}
\right.
\end{equation}
Letting $T\rightarrow\infty$ in \eqref{4.14}, one has $0<\frac{\mathcal{C}_1}{\mathcal{C}'_3}\leq0$ for $m>-2$, which is a contradiction.

{\bf Part 3: Proof of nonexistence of global weak solutions to \eqref{1.4}.} Arguing by contradiction, we assume that $u\in L^p_{\rm loc}([0,\infty)\times\overline{\Omega^c})$ is a global weak solution to \eqref{1.4}. From Lemma \ref{yinlishiyi}, we obtain $\frac{T}{\alpha+1}\int_{\partial\Omega}g(x)\Psi(x)d\sigma+J(u)\leq C[J(u)]^{\frac{1}{p}}E_1(T)$, where $E_1(T)$ is given in \eqref{4.2}. Then the rest of the proof is the same as that of Part 1.

\subsection{Proof of Theorem \ref{dinglier}}
In this subsection, we prove Theorem \ref{dinglier}. The proof is divided into four parts.

{\bf Part 1: Proofs of nonexistence of positive solutions to \eqref{1.1} and global weak solutions to \eqref{1.2}.} It is sufficient to prove that \eqref{1.2} possesses no global weak solution. Arguing by contradiction, we assume that $u\in L^p_{\rm loc}([0,\infty)\times\overline{\Omega^c})$ is a global weak solution to \eqref{1.2}. From Lemma \ref{yinlijiu}, we obtain, for sufficiently large $T$,
\begin{equation}\label{4.15}
\frac{T}{\alpha+1}\innt_{\partial\Omega}g(x)\Psi(x)d\sigma+J(u)\leq C[J(u)]^{\frac{1}{p}}E_1(T),
\end{equation}
where
\begin{equation}\label{4.16}
E_1(T)=\Xi_1(T)+\Xi_2(T).
\end{equation}
Here,
\begin{equation*}
\Xi_1(T)=
\left\{
\begin{array}{ll}
\ds T^{\frac{(p-1)(1+Nq)}{p}-1}\left(\innt_{T^{-q}<|y|<\sqrt{2}}\Psi(T^qy)dy\right)^{\frac{p-1}{p}},\ & \hbox{ if }m>0;\\
\ds T^{\frac{(p-1)(1+Nq)-mq}{p}-1}\left(\innt_{T^{-q}<|y|<\sqrt{2}}\Psi(T^qy)dy\right)^{\frac{p-1}{p}},\ & \hbox{ if }-2<m\leq0
\end{array}
\right.
\end{equation*}
and
\begin{equation}\label{4.6}
\begin{split}
\Xi_2(T)=&\left(T^{1+Nq-\frac{q(m+2p)}{p-1}}\innt_{1<|y|<\sqrt{2}}\Psi(T^qy)dy\right.\\
&\left.+~T^{1+Nq-\frac{q(m+p)}{p-1}}\innt_{1<|y|<\sqrt{2}}
\Psi^{-\frac{1}{p-1}}(T^qy)\left|\nabla\Psi(T^qy)\right|^{\frac{p}{p-1}}dy\right)^{\frac{p-1}{p}}.
\end{split}\end{equation}
According to \eqref{3.21}, we reach
\begin{equation}\label{4.19}
\frac{T}{\alpha+1}\innt_{\partial\Omega}g(x)\Psi(x)d\sigma=\mathcal{C}_4T,
\end{equation}
where $\mathcal{C}_4=\frac{N-2}{a(\alpha+1)}\int_{\partial\Omega}g(x)d\sigma>0$.

Using \eqref{3.21}, one has
\begin{equation*}
\innt_{T^{-q}<|y|<\sqrt{2}}\Psi(T^qy)dy=\innt_{T^{-q}<|y|<\sqrt{2}}\left(\frac{N-2+a}{a}-|T^qy|^{2-N}\right)dy
\leq\frac{\sqrt{2}(N-2+a)}{a}.
\end{equation*}
Then it holds that
\begin{equation}\label{4.17}
\Xi_1(T)\leq
\left\{
\begin{array}{ll}
\ds C(p,a,N)T^{\frac{(p-1)(1+Nq)}{p}-1},\ & \hbox{ if }m>0;\\
\ds C(p,a,N)T^{\frac{(p-1)(1+Nq)-mq}{p}-1},\ & \hbox{ if }-2<m\leq0.
\end{array}
\right.
\end{equation}
Moreover, by \eqref{3.21}, we obtain
\begin{equation*}
T^{1+Nq-\frac{q(m+2p)}{p-1}}\innt_{1<|y|<\sqrt{2}}\Psi(T^qy)dy\leq\frac{\left(\sqrt{2}-1\right)(N-2+a)}{a}T^{1+Nq-\frac{q(m+2p)}{p-1}}
\end{equation*}
and
\begin{equation*}\begin{split}
&~T^{1+Nq-\frac{q(m+p)}{p-1}}\innt_{1<|y|<\sqrt{2}}
\Psi^{-\frac{1}{p-1}}(T^qy)\left|\nabla\Psi(T^qy)\right|^{\frac{p}{p-1}}dy\\
=&~(N-2)^{\frac{p}{p-1}}T^{1+Nq-\frac{q(m+p)}{p-1}}\innt_{1<|y|<\sqrt{2}}\left(\frac{N-2+a}{a}-\left|T^qy\right|^{2-N}\right)^{-\frac{1}{p-1}}
\left|T^qy\right|^{\frac{p(1-N)}{p-1}}dy\\
\leq&~C(p,a,N)T^{1+Nq-\frac{q(m+2p)}{p-1}}.
\end{split}\end{equation*}
Then we reach
\begin{equation}\label{4.20}
\Xi_2(T)\leq C(p,a,N)T^{\frac{(p-1)(1+Nq)}{p}-\frac{q(m+2p)}{p}}.
\end{equation}
The combination of \eqref{4.16}, \eqref{4.17} and \eqref{4.20} yields
\begin{equation*}
E_1(T)\leq
\left\{
\begin{array}{ll}
\ds C(p,a,N)\left(T^{\frac{(p-1)(1+Nq)}{p}-1}+T^{\frac{(p-1)(1+Nq)}{p}-\frac{q(m+2p)}{p}}\right),\ & \hbox{ if }m>0;\\
\ds C(p,a,N)\left(T^{\frac{(p-1)(1+Nq)-mq}{p}-1}+T^{\frac{(p-1)(1+Nq)}{p}-\frac{q(m+2p)}{p}}\right),\ & \hbox{ if }-2<m\leq0.
\end{array}
\right.
\end{equation*}
Let
\begin{equation*}
q=
\left\{
\begin{array}{ll}
\ds \frac{p}{m+2p},\ & \hbox{ if }m>0;\\
\ds \frac{1}{2},\ & \hbox{ if }-2<m\leq0.
\end{array}
\right.
\end{equation*}
Then we arrive at
\begin{equation}\label{4.7}
E_1(T)\leq
\left\{
\begin{array}{ll}
\ds C(p,a,N)T^{\frac{(p-1)(m+2p+Np)}{p(m+2p)}-1},\ & \hbox{ if }m>0;\\
\ds C(p,a,N)T^{\frac{(p-1)(2+N)-m}{2p}-1},\ & \hbox{ if }-2<m\leq0,
\end{array}
\right.
\end{equation}
which, along with \eqref{4.15} and \eqref{4.19}, yields
\begin{equation*}
\mathcal{C}_4T+J(u)\leq
\left\{
\begin{array}{ll}
\ds \mathcal{C}_5[J(u)]^{\frac{1}{p}}T^{\frac{(p-1)(m+2p+Np)}{p(m+2p)}-1},\ & \hbox{ if }m>0;\\
\ds \mathcal{C}_5[J(u)]^{\frac{1}{p}}T^{\frac{(p-1)(2+N)-m}{2p}-1},\ & \hbox{ if }-2<m\leq0,
\end{array}
\right.
\end{equation*}
where $\mathcal{C}_5>0$ is a constant independent of $T$.
Using Young's inequality, we derive
\begin{equation*}
\mathcal{C}_4T+J(u)\leq
\left\{
\begin{array}{ll}
\ds J(u)+\mathcal{C}'_5T^{\frac{m+2p+Np}{m+2p}-\frac{p}{p-1}},\ & \hbox{ if }m>0;\\
\ds J(u)+\mathcal{C}'_5T^{\frac{Np-2-N-m}{2(p-1)}},\ & \hbox{ if }-2<m\leq0,
\end{array}
\right.
\end{equation*}
where $\mathcal{C}'_5>0$ is a constant independent of $T$. Then we have, for sufficiently large $T$,
\begin{equation}\label{4.21}
0<\frac{\mathcal{C}_4}{\mathcal{C}'_5}\leq
\left\{
\begin{array}{ll}
\ds T^{\frac{Np}{m+2p}-\frac{p}{p-1}},\ & \hbox{ if }m>0;\\
\ds T^{\frac{Np-2-N-m}{2(p-1)}-1},\ & \hbox{ if }-2<m\leq0.
\end{array}
\right.
\end{equation}
Thanks to \eqref{2.6}, one has
\begin{equation*}
\left\{
\begin{array}{ll}
\ds \frac{Np}{m+2p}-\frac{p}{p-1}<0,\ & \hbox{ if }m>0;\\
\vspace{0.01in}\\
\ds \frac{Np-2-N-m}{2(p-1)}-1<0,\ & \hbox{ if }-2<m\leq0.
\end{array}
\right.
\end{equation*}
Hence, letting $T\rightarrow\infty$ in \eqref{4.21}, we obtain $0<\frac{\mathcal{C}_4}{\mathcal{C}'_5}\leq0$ for $m>-2$, which is a contradiction.

{\bf Part 2: Proof of nonexistence of global weak solutions to \eqref{1.3}.}
Arguing by contradiction, we assume that $u\in L^p_{\rm loc}([0,\infty)\times\overline{\Omega^c})$ is a global weak solution to \eqref{1.3}. From Lemma \ref{yinlishi}, we obtain, for sufficiently large $T$,
\begin{equation}\label{4.27}
\frac{T}{\alpha+1}\innt_{\partial\Omega}g(x)\Psi(x)d\sigma+J(u)\leq C[J(u)]^{\frac{1}{p}}E_2(T),
\end{equation}
where $E_2(T)=\Xi'_1(T)+\Xi_2(T)$.
Here, $\Xi_2(T)$ is given in \eqref{4.6} and
\begin{equation*}
\Xi'_1(T)=
\left\{
\begin{array}{ll}
\ds T^{\frac{(p-1)(1+Nq)}{p}-2}\left(\innt_{T^{-q}<|y|<\sqrt{2}}\Psi(T^qy)dy\right)^{\frac{p-1}{p}},\ & \hbox{ if }m>0;\\
\ds T^{\frac{(p-1)(1+Nq)-mq}{p}-2}\left(\innt_{T^{-q}<|y|<\sqrt{2}}\Psi(T^qy)dy\right)^{\frac{p-1}{p}},\ & \hbox{ if }-2<m\leq0.
\end{array}
\right.
\end{equation*}
Similar to \eqref{4.17}, we have
\begin{equation}\label{4.29}
\Xi'_1(T)\leq
\left\{
\begin{array}{ll}
\ds C(p,a,N)T^{\frac{(p-1)(1+Nq)}{p}-2},\ & \hbox{ if }m>0;\\
\ds C(p,a,N)T^{\frac{(p-1)(1+Nq)-mq}{p}-2},\ & \hbox{ if }-2<m\leq0.
\end{array}
\right.
\end{equation}
In accordance with \eqref{4.20} and \eqref{4.29}, we derive
\begin{equation*}
E_2(T)\leq
\left\{
\begin{array}{ll}
\ds C(p,a,N)\left(T^{\frac{(p-1)(1+Nq)}{p}-2}+T^{\frac{(p-1)(1+Nq)}{p}-\frac{q(m+2p)}{p}}\right),\ & \hbox{ if }m>0;\\
\ds C(p,a,N)\left(T^{\frac{(p-1)(1+Nq)-mq}{p}-2}+T^{\frac{(p-1)(1+Nq)}{p}-\frac{q(m+2p)}{p}}\right),\ & \hbox{ if }-2<m\leq0.
\end{array}
\right.
\end{equation*}
Let
\begin{equation*}
q=
\left\{
\begin{array}{ll}
\ds \frac{2p}{m+2p},\ & \hbox{ if }m>0;\\
\ds 1,\ & \hbox{ if }-2<m\leq0.
\end{array}
\right.
\end{equation*}
Then we reach
\begin{equation}\label{4.35}
E_2(T)\leq
\left\{
\begin{array}{ll}
\ds C(p,a,N)T^{\frac{(p-1)(m+2p+2Np)}{p(m+2p)}-2},\ & \hbox{ if }m>0;\\
\ds C(p,a,N)T^{\frac{(p-1)(1+N)-m}{p}-2},\ & \hbox{ if }-2<m\leq0,
\end{array}
\right.
\end{equation}
which, together with \eqref{4.19} and \eqref{4.27}, implies
\begin{equation*}
\mathcal{C}_4T+J(u)
\leq
\left\{
\begin{array}{ll}
\ds \mathcal{C}_6[J(u)]^{\frac{1}{p}}T^{\frac{(p-1)(m+2p+2Np)}{p(m+2p)}-2},\ & \hbox{ if }m>0;\\
\ds \mathcal{C}_6[J(u)]^{\frac{1}{p}}T^{\frac{(p-1)(1+N)-m}{p}-2},\ & \hbox{ if }-2<m\leq0,
\end{array}
\right.
\end{equation*}
where $\mathcal{C}_6>0$ is a constant independent of $T$.
By Young's inequality, we obtain
\begin{equation*}
\mathcal{C}_4T+J(u)
\leq
\left\{
\begin{array}{ll}
\ds J(u)+\mathcal{C}'_6T^{\frac{m+2p+2Np}{m+2p}-\frac{2p}{p-1}},\ & \hbox{ if }m>0;\\
\ds J(u)+\mathcal{C}'_6T^{\frac{(p-1)(1+N)-m-2p}{p-1}},\ & \hbox{ if }-2<m\leq0,
\end{array}
\right.
\end{equation*}
where $\mathcal{C}'_6>0$ is a constant independent of $T$. Then it holds that, for sufficiently large $T$,
\begin{equation}\label{4.30}
0<\frac{\mathcal{C}_4}{\mathcal{C}'_6}\leq
\left\{
\begin{array}{ll}
\ds T^{\frac{2Np}{m+2p}-\frac{2p}{p-1}},\ & \hbox{ if }m>0;\\
\ds T^{\frac{N(p-1)-m-2p}{p-1}},\ & \hbox{ if }-2<m\leq0.
\end{array}
\right.
\end{equation}
Thanks to \eqref{2.6}, one has
\begin{equation*}
\left\{
\begin{array}{ll}
\ds \frac{2Np}{m+2p}-\frac{2p}{p-1}<0,\ & \hbox{ if }m>0;\\
\vspace{0.01in}\\
\ds \frac{N(p-1)-m-2p}{p-1}<0,\ & \hbox{ if }-2<m\leq0.
\end{array}
\right.
\end{equation*}
Therefore, letting $T\rightarrow\infty$ in \eqref{4.30}, we arrive at $0<\frac{\mathcal{C}_4}{\mathcal{C}'_6}\leq0$ for $m>-2$, which is a contradiction.

{\bf Part 3: Proof of nonexistence of global weak solutions to \eqref{1.4}.}
Arguing by contradiction, we assume that $u\in L^p_{\rm loc}([0,\infty)\times\overline{\Omega^c})$ is a global weak solution to \eqref{1.4}. According to Lemma \ref{yinlishiyi}, we have
$\frac{T}{\alpha+1}\int_{\partial\Omega}g(x)\Psi(x)d\sigma+J(u)\leq C[J(u)]^{\frac{1}{p}}E_1(T)$,
where $E_1(T)$ is given in \eqref{4.16}. Then the rest of the proof is the same as that of Part 1.

{\bf Part 4: Proofs of the existence of positive solutions to \eqref{1.1} and global positive solutions to \eqref{1.2}, \eqref{1.3} and \eqref{1.4}}.
Since every positive solution to \eqref{1.1} is also a global positive solution to \eqref{1.2}, \eqref{1.3} and \eqref{1.4}, it is sufficient to prove that \eqref{1.1} has a positive solution for some $g>0$.

Let
\begin{equation}\label{4.22}
u(x)=\kappa\beta^{-\gamma},\ \ \ \ \ \ \beta=|x|,\ x\in\Omega^c,
\end{equation}
where $\kappa>0$ and $\gamma>0$. Then
\begin{equation}\label{4.23}
\Delta u(x)=\kappa\gamma(\gamma-N+2)\beta^{-\gamma-2},\ \ \ x\in\Omega^c
\end{equation}
and
\begin{equation}\label{4.24}
\frac{\partial u}{\partial\nu}(x)=\kappa\gamma,\ \ \ x\in\partial\Omega.
\end{equation}
By \eqref{4.22} and \eqref{4.23}, one has
\begin{equation}\label{4.25}
\Delta u+|x|^mu^p=\kappa\gamma(\gamma-N+2)\beta^{-\gamma-2}+\kappa^p\beta^{m-\gamma p},\ \ \ x\in\Omega^c.
\end{equation}
Take
\begin{equation}\label{4.26}
\kappa=\left[\frac{m+2}{p-1}\left(N-\frac{m+2p}{p-1}\right)\right]^{\frac{1}{p-1}},\ \ \ \gamma=\frac{m+2}{p-1}.
\end{equation}
Then we obtain from \eqref{4.22}, \eqref{4.24}, \eqref{4.25} and \eqref{4.26} that
\begin{equation*}
-\Delta u=|x|^mu^p,\ \ \ x\in\Omega^c
\end{equation*}
and
\begin{equation*}
\frac{\partial u}{\partial\nu}(x)+au(x)=\kappa(\gamma+a)=\left[\frac{m+2}{p-1}\left(N-\frac{m+2p}{p-1}\right)\right]^{\frac{1}{p-1}}
\left(\frac{m+2}{p-1}+a\right),\ \ \ x\in\partial\Omega.
\end{equation*}
This proves that
\begin{equation*}
u(x)=\left[\frac{m+2}{p-1}\left(N-\frac{m+2p}{p-1}\right)\right]^{\frac{1}{p-1}}|x|^{-\frac{m+2}{p-1}},\ \ \ x\in\Omega^c
\end{equation*}
is a positive solution to \eqref{1.1} with $g\equiv\left[\frac{m+2}{p-1}\left(N-\frac{m+2p}{p-1}\right)\right]^{\frac{1}{p-1}}
\left(\frac{m+2}{p-1}+a\right)>0$.

\section{Proof of Theorem \ref{dinglilinjie}}
In this section, we will provide a detailed proof of Theorem \ref{dinglilinjie}. Before that, we need some preliminaries.
For sufficiently large $T$ and $R$, we define
\begin{equation}\label{3.19}
\hat{\phi}(t,x):=\eta(t)\hat{\xi}(x),\ \ \ (t,x)\in[0,\infty)\times\overline{\Omega^c},
\end{equation}
where $\eta(t)$ is defined in \eqref{3.4} and
\begin{equation}\label{3.20}
\hat{\xi}(x)=\Psi(x)\varrho(x)=\Psi(x)\vartheta^{\ell}\left(\frac{\ln\left(\frac{|x|}{\sqrt{R}}\right)}{\ln\left(\sqrt{R}\right)}\right),\ \ \ x\in\overline{\Omega^c},\ \ell\gg1.
\end{equation}
Here, $\Psi(x)$ is given in \eqref{3.21}, $\vartheta:\mathbb{R}\rightarrow[0,1]$ is a smooth function and
\begin{equation}\label{3.22}
\vartheta(z)=\left\{
\begin{array}{ll}
\ds 1, & \hbox{ if }-1\leq z\leq0;\\
\ds \searrow, &\hbox{ if }0<z<1;\\
\ds 0, & \hbox{ if }z\geq1.
\end{array}
\right.
\end{equation}

According to \cite[Lemmas 3.1 and 3.2]{MR4658481}, we obtain the following two lemmas.
\begin{lemma}\label{yinlishier}
For sufficiently large $T$ and $R$, the function $\hat{\phi}(t,x)$ defined in \eqref{3.19} satisfies $\hat{\phi}(t,x)\in C^2((0,\infty)\times\Omega^c)\cap C([0,\infty)\times\overline{\Omega^c})$ and the following properties: $(i)$ there exists $R>1$ such that $\hat{\phi}(\cdot,x)\equiv0$ for $|x|\geq R$; $(ii)$ there exists $T>0$ such that $\hat{\phi}(t,\cdot)\equiv0$ for $t\geq T$; $(iii)$ $\frac{\partial}{\partial\nu}\hat{\phi}(t,x)+a\hat{\phi}(t,x)=0$ for $(t,x)\in(0,\infty)\times\partial\Omega$; $(iv)$ $\hat{\phi}_t,\hat{\phi}_{tt},\Delta\hat{\phi}\in C([0,\infty)\times\overline{\Omega^c})$.
\end{lemma}

\begin{lemma}\label{yinlishisan}
Let $g\in L^1(\partial\Omega)$ and $N\geq3$. Then $\int_{\Gamma}g\hat{\phi}d\sigma dt=\frac{T(N-2)}{a(\alpha+1)}\int_{\partial\Omega}g\varrho(x)d\sigma$.
\end{lemma}

\begin{lemma}\label{yinlishiwu}
Let $m>-2$, $p=\frac{N+m}{N-2}$ and $N\geq3$. For sufficiently large $T$ and $R$, we have
\begin{eqnarray}
&&\innt_Q|x|^{-\frac{m}{p-1}}\hat{\phi}^{-\frac{1}{p-1}}|\hat{\phi}_t|^{\frac{p}{p-1}}dxdt\leq CT^{1-\frac{N+m}{m+2}}R^{\frac{2m+2N}{m+2}},\label{3.23}\\
&&\innt_Q|x|^{-\frac{m}{p-1}}\hat{\phi}^{-\frac{1}{p-1}}|\hat{\phi}_{tt}|^{\frac{p}{p-1}}dxdt\leq CT^{1-\frac{2(N+m)}{m+2}}R^{\frac{2m+2N}{m+2}},\label{3.24}\\
&&\innt_Q|x|^{-\frac{m}{p-1}}\hat{\phi}^{-\frac{1}{p-1}}|\Delta\hat{\phi}|^{\frac{p}{p-1}}dxdt\leq CT\left[(\ln R)^{1-\frac{2(N+m)}{m+2}}+(\ln R)^{1-\frac{N+m}{m+2}}\right],\label{3.25}
\end{eqnarray}
where $C>0$ is a constant independent of $T$ and $R$.
\end{lemma}
\begin{proof}
First, we prove \eqref{3.23}. By \eqref{3.19} and \eqref{3.4}, we obtain
\begin{equation}\label{3.26}
\innt_Q|x|^{-\frac{m}{p-1}}\hat{\phi}^{-\frac{1}{p-1}}|\hat{\phi}_t|^{\frac{p}{p-1}}dxdt=\alpha^{\frac{p}{p-1}}T^{-\alpha}
\left(\innt_0^T(T-t)^{\alpha-\frac{p}{p-1}}dt\right)\left(\innt_{\Omega^c}|x|^{-\frac{m}{p-1}}\hat{\xi}(x)dx\right).
\end{equation}
Since $p=\frac{N+m}{N-2}$, one has
\begin{equation}\label{3.27}
\alpha^{\frac{p}{p-1}}T^{-\alpha}
\left(\innt_0^T(T-t)^{\alpha-\frac{p}{p-1}}dt\right)=\frac{\alpha^{\frac{N+m}{m+2}}(m+2)}{\alpha(m+2)-N+2}T^{1-\frac{N+m}{m+2}}.
\end{equation}
It follows from \eqref{3.20}, \eqref{3.21}, \eqref{3.22} and $p=\frac{N+m}{N-2}$ that
\begin{equation}\label{3.28}
\begin{split}
\innt_{\Omega^c}|x|^{-\frac{m}{p-1}}\hat{\xi}(x)dx&=\innt_{1<|x|<R}|x|^{-\frac{m}{p-1}}\left(\frac{N-2+a}{a}-|x|^{2-N}\right)
\vartheta^{\ell}\left(\frac{\ln\left(\frac{|x|}{\sqrt{R}}\right)}{\ln\left(\sqrt{R}\right)}\right)dx\\
&\leq\omega_N\innt_{1<r<R}r^{N-1-\frac{m}{p-1}}\left(\frac{N-2+a}{a}-r^{2-N}\right)dr\\
&\leq\frac{\omega_N(N-2+a)(m+2)}{2a(m+N)}R^{\frac{2m+2N}{m+2}},
\end{split}\end{equation}
where $\omega_N$ is the surface area of the unit sphere. The combination of \eqref{3.26}, \eqref{3.27} and \eqref{3.28} yields \eqref{3.23}.

Second, we prove \eqref{3.24}. From \eqref{3.19} and \eqref{3.4}, we have
\begin{equation}\label{3.29}
\innt_Q|x|^{-\frac{m}{p-1}}\hat{\phi}^{-\frac{1}{p-1}}|\hat{\phi}_{tt}|^{\frac{p}{p-1}}dxdt
=[\alpha(\alpha-1)]^{\frac{p}{p-1}}T^{-\alpha}
\left(\innt_0^T(T-t)^{\alpha-\frac{2p}{p-1}}dt\right)\left(\innt_{\Omega^c}|x|^{-\frac{m}{p-1}}\hat{\xi}(x)dx\right).
\end{equation}
Noting that $p=\frac{N+m}{N-2}$, we obtain
\begin{equation*}
[\alpha(\alpha-1)]^{\frac{p}{p-1}}T^{-\alpha}
\left(\innt_0^T(T-t)^{\alpha-\frac{2p}{p-1}}dt\right)=\frac{(m+2)[\alpha(\alpha-1)]^{\frac{N+m}{m+2}}}{\alpha(m+2)-2N-m+2}T^{1-\frac{2(N+m)}{m+2}},
\end{equation*}
which, along with \eqref{3.28} and \eqref{3.29}, yields \eqref{3.24}.

Finally, we prove \eqref{3.25}. According to \eqref{3.19} and \eqref{3.4}, we reach
\begin{equation}\label{3.33}
\innt_Q|x|^{-\frac{m}{p-1}}\hat{\phi}^{-\frac{1}{p-1}}|\Delta\hat{\phi}|^{\frac{p}{p-1}}dxdt
=\frac{T}{\alpha+1}\left(\innt_{\Omega^c}|x|^{-\frac{m}{p-1}}\hat{\xi}^{-\frac{1}{p-1}}(x)|\Delta\hat{\xi}(x)|^{\frac{p}{p-1}}dx\right).
\end{equation}
It is clear from \eqref{3.20} that
\begin{equation}\label{3.30}
\innt_{\Omega^c}|x|^{-\frac{m}{p-1}}\hat{\xi}^{-\frac{1}{p-1}}(x)|\Delta\hat{\xi}(x)|^{\frac{p}{p-1}}dx
=\innt_{|x|>\sqrt{R}}|x|^{-\frac{m}{p-1}}\hat{\xi}^{-\frac{1}{p-1}}(x)|\Delta\hat{\xi}(x)|^{\frac{p}{p-1}}dx.
\end{equation}
By \cite[(3.15)]{MR4658481}, we have
\begin{equation}\label{3.31}
|\Delta\hat{\xi}(x)|\leq C\Psi(x)\left(\frac{1}{|x|^2\ln^2\sqrt{R}}\varrho^{\frac{\ell-2}{\ell}}(x)
+\frac{1}{|x|^2\ln\sqrt{R}}\varrho^{\frac{\ell-1}{\ell}}(x)\right),
\end{equation}
where $C>0$ is a constant independent of $R$.

Inserting \eqref{3.31} into \eqref{3.30} and making use of \eqref{3.20} and \eqref{3.22}, we obtain
\begin{equation*}\begin{split}
&~\innt_{\Omega^c}|x|^{-\frac{m}{p-1}}\hat{\xi}^{-\frac{1}{p-1}}(x)|\Delta\hat{\xi}(x)|^{\frac{p}{p-1}}dx\\
\leq&~C\innt_{|x|>\sqrt{R}}|x|^{-\frac{m}{p-1}}\left[\Psi(x)\varrho(x)\right]^{-\frac{1}{p-1}}
\left|\Psi(x)\left(\frac{1}{|x|^2\ln^2\sqrt{R}}\varrho^{\frac{\ell-2}{\ell}}(x)
+\frac{1}{|x|^2\ln\sqrt{R}}\varrho^{\frac{\ell-1}{\ell}}(x)\right)\right|^{\frac{p}{p-1}}dx\\
\leq&~C\innt_{|x|>\sqrt{R}}|x|^{-\frac{m}{p-1}}\Psi(x)\varrho^{-\frac{1}{p-1}}(x)\left(\frac{1}{|x|^2\ln^2\sqrt{R}}\varrho^{\frac{\ell-2}{\ell}}(x)\right)^{\frac{p}{p-1}}dx\\
&+C\innt_{|x|>\sqrt{R}}|x|^{-\frac{m}{p-1}}\Psi(x)\varrho^{-\frac{1}{p-1}}(x)\left(\frac{1}{|x|^2\ln\sqrt{R}}\varrho^{\frac{\ell-1}{\ell}}(x)\right)^{\frac{p}{p-1}}dx\\
\end{split}\end{equation*}
\begin{equation*}\begin{split}
=&~C\innt_{\sqrt{R}<|x|<R}|x|^{-\frac{m}{p-1}}\Psi(x)\varrho^{1-\frac{2p}{\ell(p-1)}}(x)\left(\frac{1}{|x|^2\ln^2\sqrt{R}}\right)^{\frac{p}{p-1}}dx\\
&+C\innt_{\sqrt{R}<|x|<R}|x|^{-\frac{m}{p-1}}\Psi(x)\varrho^{1-\frac{p}{\ell(p-1)}}(x)\left(\frac{1}{|x|^2\ln\sqrt{R}}\right)^{\frac{p}{p-1}}dx\\
\leq&~C\innt_{\sqrt{R}<|x|<R}|x|^{-\frac{m}{p-1}}\Psi(x)\left(\frac{1}{|x|^2\ln^2\sqrt{R}}\right)^{\frac{p}{p-1}}dx
+C\innt_{\sqrt{R}<|x|<R}|x|^{-\frac{m}{p-1}}\Psi(x)\left(\frac{1}{|x|^2\ln\sqrt{R}}\right)^{\frac{p}{p-1}}dx.
\end{split}\end{equation*}
Noting that $p=\frac{N+m}{N-2}$ and $N\geq3$, we infer from \eqref{3.21} that
\begin{equation*}\begin{split}
&~\innt_{\sqrt{R}<|x|<R}|x|^{-\frac{m}{p-1}}\Psi(x)\left(\frac{1}{|x|^2\ln^2\sqrt{R}}\right)^{\frac{p}{p-1}}dx\\
=&~\innt_{\sqrt{R}<|x|<R}|x|^{-\frac{m(N-2)}{m+2}}\left(\frac{N-2+a}{a}-|x|^{2-N}\right)\left(\frac{1}{|x|^2\ln^2\sqrt{R}}\right)^{\frac{N+m}{m+2}}dx\\
=&~2^{\frac{2(N+m)}{m+2}}(\ln R)^{-\frac{2(N+m)}{m+2}}\innt_{\sqrt{R}<|x|<R}|x|^{-N}\left(\frac{N-2+a}{a}-|x|^{2-N}\right)dx\\
\leq&~\frac{2^{\frac{2(N+m)}{m+2}}\omega_N(N-2+a)}{a}(\ln R)^{1-\frac{2(N+m)}{m+2}}
\end{split}\end{equation*}
and
\begin{equation*}
\innt_{\sqrt{R}<|x|<R}|x|^{-\frac{m}{p-1}}\Psi(x)\left(\frac{1}{|x|^2\ln\sqrt{R}}\right)^{\frac{p}{p-1}}dx
\leq\frac{2^{\frac{N+m}{m+2}}\omega_N(N-2+a)}{a}(\ln R)^{1-\frac{N+m}{m+2}},
\end{equation*}
where $\omega_N$ denotes the surface area of the unit sphere.

Therefore, it holds that
\begin{equation}\label{3.32}
\innt_{\Omega^c}|x|^{-\frac{m}{p-1}}\hat{\xi}^{-\frac{1}{p-1}}(x)|\Delta\hat{\xi}(x)|^{\frac{p}{p-1}}dx\leq
C\left[(\ln R)^{1-\frac{2(N+m)}{m+2}}+(\ln R)^{1-\frac{N+m}{m+2}}\right],
\end{equation}
where $C>0$ is a constant independent of $R$. The combination of \eqref{3.33} and \eqref{3.32} yields \eqref{3.25}.
\end{proof}

Next, we prove Theorem \ref{dinglilinjie}. The proof is divided into three parts.

{\bf Part 1: Proofs of nonexistence of positive solutions to \eqref{1.1} and global weak solutions to \eqref{1.2}.} It is sufficient to prove that \eqref{1.2} possesses no global weak solution. Arguing by contradiction, we assume that $u\in L^p_{\rm loc}([0,\infty)\times\overline{\Omega^c})$ is a global weak solution to \eqref{1.2}. It follows from Definition \ref{weak solution2}, Lemma \ref{yinlishier}, H\"{o}lder's inequality and Young's inequality that
\begin{equation*}\begin{split}
&~\innt_\Gamma g\hat{\phi} d\sigma dt+\innt_Q|x|^m|u|^p\hat{\phi} dxdt+\innt_{\Omega^c}u_0(x)\hat{\phi}(0,x)dx\\
\leq&~\innt_Q\left(|x|^{\frac{m}{p}}|u|\hat{\phi}^{\frac{1}{p}}\right)\left(|x|^{-\frac{m}{p}}\hat{\phi}^{-\frac{1}{p}}|\hat{\phi}_t|\right)dxdt
+\innt_Q\left(|x|^{\frac{m}{p}}|u|\hat{\phi}^{\frac{1}{p}}\right)\left(|x|^{-\frac{m}{p}}\hat{\phi}^{-\frac{1}{p}}|\Delta\hat{\phi}|\right)dxdt\\
\end{split}\end{equation*}
\begin{equation}\label{4.45}
\begin{split}
\leq&~\left(\innt_Q|x|^m|u|^p\hat{\phi} dxdt\right)^{\frac{1}{p}}\left(\innt_Q|x|^{-\frac{m}{p-1}}\hat{\phi}^{-\frac{1}{p-1}}|\hat{\phi}_t|^{\frac{p}{p-1}}dxdt\right)^{\frac{p-1}{p}}\\
&+\left(\innt_Q|x|^m|u|^p\hat{\phi} dxdt\right)^{\frac{1}{p}}\left(\innt_Q|x|^{-\frac{m}{p-1}}\hat{\phi}^{-\frac{1}{p-1}}|\Delta\hat{\phi}|^{\frac{p}{p-1}}dxdt\right)^{\frac{p-1}{p}}\\
\leq&~\frac{1}{2}\innt_Q|x|^m|u|^p\hat{\phi} dxdt+\frac{p-1}{p}\left(\frac{p}{2}\right)^{-\frac{1}{p-1}}\innt_Q|x|^{-\frac{m}{p-1}}\hat{\phi}^{-\frac{1}{p-1}}|\hat{\phi}_t|^{\frac{p}{p-1}}dxdt\\
&+\frac{1}{2}\innt_Q|x|^m|u|^p\hat{\phi} dxdt+\frac{p-1}{p}\left(\frac{p}{2}\right)^{-\frac{1}{p-1}}\innt_Q|x|^{-\frac{m}{p-1}}\hat{\phi}^{-\frac{1}{p-1}}|\Delta\hat{\phi}|^{\frac{p}{p-1}}dxdt,
\end{split}\end{equation}
which, along with \eqref{3.20}, \eqref{3.22}, Lemma \ref{yinlishisan}, $u_0(x)\geq0$, $\hat{\phi}(0,x)\geq0$ and Lemma \ref{yinlishiwu}, yields
\begin{equation*}
\frac{T(N-2)}{a(\alpha+1)}\!\innt_{\partial\Omega}\!gd\sigma=\frac{T(N-2)}{a(\alpha+1)}\!\innt_{\partial\Omega}\!g\varrho(x)d\sigma
\leq CT^{1-\frac{N+m}{m+2}}R^{\frac{2m+2N}{m+2}}
\!+CT\!\left[(\ln R)^{1-\frac{2(N+m)}{m+2}}\!+(\ln R)^{1-\frac{N+m}{m+2}}\right],
\end{equation*}
where $C>0$ is a constant independent of $T$ and $R$.
Setting $T=R^i$ with $i>2$, we obtain from \eqref{2.12} that
\begin{equation}\label{4.42}
0<\frac{N-2}{a(\alpha+1)}\innt_{\partial\Omega}gd\sigma\leq
CR^{\frac{(2-i)(m+N)}{m+2}}
+C\left[(\ln R)^{1-\frac{2(N+m)}{m+2}}+(\ln R)^{1-\frac{N+m}{m+2}}\right].
\end{equation}
Letting $R\rightarrow\infty$ in \eqref{4.42}, we reach $0<\frac{N-2}{a(\alpha+1)}\int_{\partial\Omega}gd\sigma\leq0$, which is a contradiction.

{\bf Part 2: Proof of nonexistence of global weak solutions to \eqref{1.3}.} Arguing by contradiction, we assume that $u\in L^p_{\rm loc}([0,\infty)\times\overline{\Omega^c})$ is a global weak solution to \eqref{1.3}. By Definition \ref{weak solution3}, Lemma \ref{yinlishier}, H\"{o}lder's inequality and Young's inequality, we derive
\begin{equation}\label{4.49}
\begin{split}
&~\innt_\Gamma g\hat{\phi} d\sigma dt+\innt_Q|x|^m|u|^p\hat{\phi} dxdt+\innt_{\Omega^c}u_1(x)\hat{\phi}(0,x)dx-\innt_{\Omega^c}u_0(x)\hat{\phi}_t(0,x)dx\\
\leq&~\frac{1}{2}\innt_Q|x|^m|u|^p\hat{\phi} dxdt+\frac{p-1}{p}\left(\frac{p}{2}\right)^{-\frac{1}{p-1}}\innt_Q|x|^{-\frac{m}{p-1}}\hat{\phi}^{-\frac{1}{p-1}}|\hat{\phi}_{tt}|^{\frac{p}{p-1}}dxdt\\
&+\frac{1}{2}\innt_Q|x|^m|u|^p\hat{\phi} dxdt+\frac{p-1}{p}\left(\frac{p}{2}\right)^{-\frac{1}{p-1}}\innt_Q|x|^{-\frac{m}{p-1}}\hat{\phi}^{-\frac{1}{p-1}}|\Delta\hat{\phi}|^{\frac{p}{p-1}}dxdt,
\end{split}\end{equation}
which, together with \eqref{3.20}, \eqref{3.22}, Lemma \ref{yinlishisan}, $u_0(x)\geq0$, $u_1(x)\geq0$, $\hat{\phi}(0,x)\geq0$, $\hat{\phi_t}(0,x)\leq0$ and Lemma \ref{yinlishiwu}, implies
\begin{equation*}
\frac{T(N-2)}{a(\alpha+1)}\!\innt_{\partial\Omega}\!gd\sigma=\frac{T(N-2)}{a(\alpha+1)}\!\innt_{\partial\Omega}\!g\varrho(x)d\sigma
\leq CT^{1-\frac{2(N+m)}{m+2}}\!R^{\frac{2m+2N}{m+2}}
\!+CT\!\left[\!(\ln R)^{1-\frac{2(N+m)}{m+2}}\!+(\ln R)^{1-\frac{N+m}{m+2}}\!\right],
\end{equation*}
where $C>0$ is a constant independent of $T$ and $R$.
Setting $T=R^i$ with $i>1$, it follows from \eqref{2.12} that
\begin{equation}\label{4.43}
0<\frac{N-2}{a(\alpha+1)}\innt_{\partial\Omega}gd\sigma
\leq CR^{\frac{(2-2i)(m+N)}{m+2}}+C\left[(\ln R)^{1-\frac{2(N+m)}{m+2}}+(\ln R)^{1-\frac{N+m}{m+2}}\right].
\end{equation}
Letting $R\rightarrow\infty$ in \eqref{4.43}, we obtain a contradiction.

{\bf Part 3: Proof of nonexistence of global weak solutions to \eqref{1.4}.} Arguing by contradiction, we assume that $u\in L^p_{\rm loc}([0,\infty)\times\overline{\Omega^c})$ is a global weak solution to \eqref{1.4}. From Definition \ref{weak solution4}, Lemma \ref{yinlishier}, H\"{o}lder's inequality and Young's inequality, we have
\begin{equation}\label{4.51}
\begin{split}
&~\innt_\Gamma g\hat{\phi} d\sigma dt+\innt_Q|x|^m|u|^p\hat{\phi} dxdt
+\innt_{\Omega^c}(u_0(x)+u_1(x))\hat{\phi}(0,x)dx-\innt_{\Omega^c}u_0(x)\hat{\phi}_t(0,x)dx\\
\leq&~\frac{1}{3}\innt_Q|x|^m|u|^p\hat{\phi} dxdt+\frac{p-1}{p}\left(\frac{p}{3}\right)^{-\frac{1}{p-1}}\innt_Q|x|^{-\frac{m}{p-1}}\hat{\phi}^{-\frac{1}{p-1}}|\hat{\phi}_{tt}|^{\frac{p}{p-1}}dxdt\\
&+\frac{1}{3}\innt_Q|x|^m|u|^p\hat{\phi} dxdt+\frac{p-1}{p}\left(\frac{p}{3}\right)^{-\frac{1}{p-1}}\innt_Q|x|^{-\frac{m}{p-1}}\hat{\phi}^{-\frac{1}{p-1}}|\hat{\phi}_t|^{\frac{p}{p-1}}dxdt\\
&+\frac{1}{3}\innt_Q|x|^m|u|^p\hat{\phi} dxdt+\frac{p-1}{p}\left(\frac{p}{3}\right)^{-\frac{1}{p-1}}\innt_Q|x|^{-\frac{m}{p-1}}\hat{\phi}^{-\frac{1}{p-1}}|\Delta\hat{\phi}|^{\frac{p}{p-1}}dxdt,
\end{split}\end{equation}
which, along with \eqref{3.20}, \eqref{3.22}, Lemma \ref{yinlishisan}, $u_0(x)\geq0$, $u_1(x)\geq0$, $\hat{\phi}(0,x)\geq0$, $\hat{\phi_t}(0,x)\leq0$ and Lemma \ref{yinlishiwu}, yields
\begin{equation*}\begin{split}
\frac{T(N-2)}{a(\alpha+1)}\innt_{\partial\Omega}gd\sigma=&~\frac{T(N-2)}{a(\alpha+1)}\innt_{\partial\Omega}g\varrho(x)d\sigma\\
\leq&~CT^{1-\frac{2(N+m)}{m+2}}R^{\frac{2m+2N}{m+2}}
\!+CT^{1-\frac{N+m}{m+2}}R^{\frac{2m+2N}{m+2}}
\!+CT\!\left[(\ln R)^{1-\frac{2(N+m)}{m+2}}+(\ln R)^{1-\frac{N+m}{m+2}}\right],
\end{split}\end{equation*}
where $C>0$ is a constant independent of $T$ and $R$.
Setting $T=R^i$ with $i>2$ and using \eqref{2.12}, we arrive at
\begin{equation}\label{4.44}
0<\frac{N-2}{a(\alpha+1)}\innt_{\partial\Omega}gd\sigma
\leq CR^{\frac{(2-2i)(m+N)}{m+2}}+CR^{\frac{(2-i)(m+N)}{m+2}}+C\left[(\ln R)^{1-\frac{2(N+m)}{m+2}}+(\ln R)^{1-\frac{N+m}{m+2}}\right].
\end{equation}
Letting $R\rightarrow\infty$ in \eqref{4.44}, we obtain a contradiction.

\section{Proofs of Theorems \ref{dingliwu}-\ref{dingliba}}
In this section, we will prove Theorems \ref{dingliwu}, \ref{dingliliu} and \ref{dingliba}. Before that, we need some preliminaries.
\subsection{Preliminaries}
For sufficiently large $T$ and $R$, we define
\begin{equation}\label{3.34}
\tilde{\phi}(t,x):=\eta(t)\tilde{\xi}(x),\ \ \ (t,x)\in[0,\infty)\times\overline{\Omega^c},
\end{equation}
where $\eta(t)$ is defined in \eqref{3.4} and
\begin{equation}\label{3.35}
\tilde{\xi}(x)=\Psi(x)\varpi^{\varepsilon}\left(\frac{|x|}{R}\right),\ \ \ x\in\overline{\Omega^c},\ \varepsilon\gg1.
\end{equation}
Here, $\Psi(x)$ is given in \eqref{3.21}, $\varpi:\mathbb{R}\rightarrow[0,1]$ is a smooth function and
\begin{equation}\label{3.36}
\varpi(z)=\left\{
\begin{array}{ll}
\ds 1, & \hbox{ if }0\leq z\leq1;\\
\ds \searrow, &\hbox{ if }1<z<2;\\
\ds 0, & \hbox{ if }z\geq2.
\end{array}
\right.
\end{equation}

Similar to Lemma \ref{yinlishier}, we obtain the following lemma.
\begin{lemma}\label{yinlishiliu}
For sufficiently large $T$ and $R$, the function $\tilde{\phi}(t,x)$ defined in \eqref{3.34} satisfies $\tilde{\phi}(t,x)\in C^2((0,\infty)\times\Omega^c)\cap C([0,\infty)\times\overline{\Omega^c})$ and the following properties: $(i)$ there exists $R>1$ such that $\tilde{\phi}(\cdot,x)\equiv0$ for $|x|\geq R$; $(ii)$ there exists $T>0$ such that $\tilde{\phi}(t,\cdot)\equiv0$ for $t\geq T$; $(iii)$ $\frac{\partial}{\partial\nu}\tilde{\phi}(t,x)+a\tilde{\phi}(t,x)=0$ for $(t,x)\in(0,\infty)\times\partial\Omega$; $(iv)$ $\tilde{\phi}_t,\tilde{\phi}_{tt},\Delta\tilde{\phi}\in C([0,\infty)\times\overline{\Omega^c})$.
\end{lemma}

\begin{lemma}\label{yinlishiqi}
Let $m>-2$, $p>1$ and $N\geq3$. For sufficiently large $T$ and $R$, we have
\begin{eqnarray}
&&\innt_Q|x|^{-\frac{m}{p-1}}\tilde{\phi}^{-\frac{1}{p-1}}|\tilde{\phi}_t|^{\frac{p}{p-1}}dxdt\leq
\left\{
\begin{array}{ll}
\ds K_1T^{1-\frac{p}{p-1}}\ln(2R),\ & \hbox{ if }N=\frac{m}{p-1};\\
\ds K_2T^{1-\frac{p}{p-1}}\left[(2R)^{N-\frac{m}{p-1}}-1\right],\ & \hbox{ if }N\neq\frac{m}{p-1},
\end{array}
\right.\label{3.37}\\
&&\innt_Q|x|^{-\frac{m}{p-1}}\tilde{\phi}^{-\frac{1}{p-1}}|\tilde{\phi}_{tt}|^{\frac{p}{p-1}}dxdt\leq
\left\{
\begin{array}{ll}
\ds K_3T^{1-\frac{2p}{p-1}}\ln(2R),\ & \hbox{ if }N=\frac{m}{p-1};\\
\ds K_4T^{1-\frac{2p}{p-1}}\left[(2R)^{N-\frac{m}{p-1}}-1\right],\ & \hbox{ if }N\neq\frac{m}{p-1},
\end{array}
\right.\label{3.38}\\
&&\innt_Q|x|^{-\frac{m}{p-1}}\tilde{\phi}^{-\frac{1}{p-1}}|\Delta\tilde{\phi}|^{\frac{p}{p-1}}dxdt\leq K_5TR^{N-\frac{m+2p}{p-1}},\label{3.39}
\end{eqnarray}
where $K_1=\frac{\omega_N\alpha^{\frac{p}{p-1}}(p-1)(N-2+a)}{a[\alpha(p-1)-1]}$, $K_2=\frac{\omega_N\alpha^{\frac{p}{p-1}}(p-1)^2(N-2+a)}{a[N(p-1)-m][\alpha(p-1)-1]}$, $K_3=\frac{\omega_N(p-1)(N-2+a)[\alpha(\alpha-1)]^{\frac{p}{p-1}}}{a[(\alpha+1)(p-1)-2p]}$, $K_4=\frac{\omega_N(p-1)^2[\alpha(\alpha-1)]^{\frac{p}{p-1}}(N-2+a)}{a[N(p-1)-m][(\alpha+1)(p-1)-2p]}$ and
\begin{equation*}
K_5=\left\{
\begin{array}{ll}
\ds \frac{K_*\omega_N(\ln2)}{a(\alpha+1)},\ & \hbox{ if }N=\frac{m}{p-1};\\
\ds \frac{K_*\omega_N\left(2^{N-\frac{m}{p-1}}-1\right)(p-1)}{a(\alpha+1)[N(p-1)-m]},\ & \hbox{ if }N\neq\frac{m}{p-1}.
\end{array}
\right.
\end{equation*}
Here, $\omega_N$ denotes the surface area of the unit sphere and
\begin{equation}\label{jiajiajia}
\begin{split}
&K_*=(N-2+a)\left[\varepsilon M_2+\varepsilon M_1(N-1+2a)+\varepsilon M_1^2(\varepsilon-1)\right]^{\frac{p}{p-1}},\\ &M_1=\sup\limits_{z\in[1,2]}|\varpi'(z)|,\ \ \ \ \ \ M_2=\sup\limits_{z\in[1,2]}|\varpi''(z)|.
\end{split}\end{equation}
\end{lemma}
\begin{proof}
First, we prove \eqref{3.37}. From \eqref{3.34} and \eqref{3.4}, one has
\begin{equation}\label{3.40}
\innt_Q|x|^{-\frac{m}{p-1}}\tilde{\phi}^{-\frac{1}{p-1}}|\tilde{\phi}_t|^{\frac{p}{p-1}}dxdt
=\frac{\alpha^{\frac{p}{p-1}}(p-1)}{\alpha(p-1)-1}T^{1-\frac{p}{p-1}}\left(\innt_{\Omega^c}|x|^{-\frac{m}{p-1}}\tilde{\xi}(x)dx\right).
\end{equation}
In accordance with \eqref{3.35}, \eqref{3.21}, $N\geq3$ and \eqref{3.36}, we reach
\begin{equation}\label{3.41}
\begin{split}
\innt_{\Omega^c}|x|^{-\frac{m}{p-1}}\tilde{\xi}(x)dx&=\innt_{1<|x|<2R}|x|^{-\frac{m}{p-1}}\left(\frac{N-2+a}{a}-|x|^{2-N}\right)\varpi^\varepsilon\left(\frac{|x|}{R}\right)dx\\
&\leq\omega_N\innt_{1<r<2R}r^{N-1-\frac{m}{p-1}}\left(\frac{N-2+a}{a}-r^{2-N}\right)dr\\
&\leq\left\{
\begin{array}{ll}
\ds \frac{\omega_N(N-2+a)}{a}\ln(2R),\ & \hbox{ if }N=\frac{m}{p-1};\\
\ds \frac{\omega_N(N-2+a)(p-1)}{a[N(p-1)-m]}\left[(2R)^{N-\frac{m}{p-1}}-1\right],\ & \hbox{ if }N\neq\frac{m}{p-1},
\end{array}
\right.
\end{split}\end{equation}
where $\omega_N$ denotes the surface area of the unit sphere. The combination of \eqref{3.40} and \eqref{3.41} yields \eqref{3.37}.

Second, we prove \eqref{3.38}. According to \eqref{3.34} and \eqref{3.4}, we obtain
\begin{equation*}
\innt_Q|x|^{-\frac{m}{p-1}}\tilde{\phi}^{-\frac{1}{p-1}}|\tilde{\phi}_{tt}|^{\frac{p}{p-1}}dxdt
=\frac{(p-1)[\alpha(\alpha-1)]^{\frac{p}{p-1}}}{(\alpha+1)(p-1)-2p}T^{1-\frac{2p}{p-1}}\left(\innt_{\Omega^c}|x|^{-\frac{m}{p-1}}\tilde{\xi}(x)dx\right),
\end{equation*}
which, along with \eqref{3.41}, yields \eqref{3.38}.

Finally, we prove \eqref{3.39}. By \eqref{3.34} and \eqref{3.4}, we have
\begin{equation}\label{3.42}
\innt_Q|x|^{-\frac{m}{p-1}}\tilde{\phi}^{-\frac{1}{p-1}}|\Delta\tilde{\phi}|^{\frac{p}{p-1}}dxdt
=\frac{T}{\alpha+1}\left(\innt_{\Omega^c}|x|^{-\frac{m}{p-1}}\tilde{\xi}^{-\frac{1}{p-1}}(x)|\Delta\tilde{\xi}(x)|^{\frac{p}{p-1}}dx\right).
\end{equation}
It follows from \eqref{3.35}, \eqref{3.36} and \eqref{3.21} that
\begin{equation*}\begin{split}
&~\innt_{\Omega^c}|x|^{-\frac{m}{p-1}}\tilde{\xi}^{-\frac{1}{p-1}}(x)|\Delta\tilde{\xi}(x)|^{\frac{p}{p-1}}dx\\
=&~\innt_{|x|>R}|x|^{-\frac{m}{p-1}}\left[\Psi(x)\varpi^{\varepsilon}\left(\frac{|x|}{R}\right)\right]^{-\frac{1}{p-1}}
\left|2\nabla\Psi(x)\cdot\nabla\left[\varpi^{\varepsilon}\left(\frac{|x|}{R}\right)\right]
+\Psi(x)\Delta\left[\varpi^{\varepsilon}\left(\frac{|x|}{R}\right)\right]\right|^{\frac{p}{p-1}}dx\\
\leq&~\innt_{R<|x|<2R}|x|^{-\frac{m}{p-1}}\left[\Psi(x)\varpi^{\varepsilon}\left(\frac{|x|}{R}\right)\right]^{-\frac{1}{p-1}}
\left[\frac{2\varepsilon M_1(N-2)}{R^N}\varpi^{\varepsilon-1}\!\left(\frac{|x|}{R}\right)\right.\\
&~~~~~~~~~~~~~~~\left.+~\frac{\Psi(x)}{R^2}\varpi^{\varepsilon-2}\!\left(\frac{|x|}{R}\right)\left(\varepsilon M_2\varpi\!\left(\frac{|x|}{R}\right)+\varepsilon M_1(N-1)\varpi\!\left(\frac{|x|}{R}\right)+\varepsilon M_1^2(\varepsilon-1)\right)\right]^{\frac{p}{p-1}}dx\\
\leq&~\innt_{R<|x|<2R}|x|^{-\frac{m}{p-1}}\left[\Psi(x)\varpi^{\varepsilon}\left(\frac{|x|}{R}\right)\right]^{-\frac{1}{p-1}}\\
&~~~~~~~~~~~~~~~\times
\left[\frac{\Psi(x)}{R^2}\varpi^{\varepsilon-2}\left(\frac{|x|}{R}\right)\left(\varepsilon M_2+\varepsilon M_1(N-1+2a)+\varepsilon M_1^2(\varepsilon-1)\right)\right]^{\frac{p}{p-1}}dx\\
\end{split}\end{equation*}
\begin{equation*}\begin{split}
=&~R^{-\frac{2p}{p-1}}\left[\varepsilon M_2+\varepsilon M_1(N-1+2a)+\varepsilon M_1^2(\varepsilon-1)\right]^{\frac{p}{p-1}}
\innt_{R<|x|<2R}|x|^{-\frac{m}{p-1}}\Psi(x)\varpi^{\varepsilon-\frac{2p}{p-1}}\left(\frac{|x|}{R}\right)dx\\
\leq&~\frac{K_*R^{N-\frac{m+2p}{p-1}}}{a}\innt_{1<|y|<2}|y|^{-\frac{m}{p-1}}\varpi^{\varepsilon-\frac{2p}{p-1}}(|y|)dy\\
\leq&~\left\{
\begin{array}{ll}
\ds \frac{K_*\omega_N(\ln2)R^{N-\frac{m+2p}{p-1}}}{a},\ & \hbox{ if }N=\frac{m}{p-1};\\
\ds \frac{K_*\omega_NR^{N-\frac{m+2p}{p-1}}\left(2^{N-\frac{m}{p-1}}-1\right)(p-1)}{a[N(p-1)-m]},\ & \hbox{ if }N\neq\frac{m}{p-1},
\end{array}
\right.
\end{split}\end{equation*}
where $K_*,M_1,M_2$ are given in \eqref{jiajiajia}. Inserting the above inequality into \eqref{3.42}, we obtain \eqref{3.39}.
\end{proof}

\subsection{Proof of Theorem \ref{dingliwu}}
In this subsection, we prove Theorem \ref{dingliwu}. The proof is divided into three parts.

{\bf Part 1: Proof of nonexistence of global weak solutions to \eqref{1.2}.} Arguing by contradiction, we assume that $u\in L^p_{\rm loc}([0,\infty)\times\overline{\Omega^c})$ is a global weak solution to \eqref{1.2}. Similar to \eqref{4.45}, we deduce from Definition \ref{weak solution2} and Lemma \ref{yinlishiliu} that
\begin{equation*}\begin{split}
&~\innt_\Gamma g\tilde{\phi} d\sigma dt+\innt_{\Omega^c}u_0(x)\tilde{\phi}(0,x)dx\\
\leq&~\frac{p-1}{p}\left(\frac{p}{2}\right)^{-\frac{1}{p-1}}\left(\innt_Q|x|^{-\frac{m}{p-1}}\tilde{\phi}^{-\frac{1}{p-1}}|\tilde{\phi}_t|^{\frac{p}{p-1}}dxdt
+\innt_Q|x|^{-\frac{m}{p-1}}\tilde{\phi}^{-\frac{1}{p-1}}|\Delta\tilde{\phi}|^{\frac{p}{p-1}}dxdt\right),
\end{split}\end{equation*}
which, together with $g\geq0$ and Lemma \ref{yinlishiqi}, implies
\begin{equation*}
\innt_{\Omega^c}u_0(x)\tilde{\phi}(0,x)dx
\leq\!
\left\{
\begin{array}{ll}
\ds \frac{p-1}{p}\left(\frac{p}{2}\right)^{-\frac{1}{p-1}}\left(K_1T^{1-\frac{p}{p-1}}\ln(2R)+K_5TR^{N-\frac{m+2p}{p-1}}\right),\ & \hbox{ if }N=\frac{m}{p-1};\\
\ds \frac{p-1}{p}\left(\frac{p}{2}\right)^{-\frac{1}{p-1}}\left\{K_2T^{1-\frac{p}{p-1}}\left[(2R)^{N-\frac{m}{p-1}}-1\right]+K_5TR^{N-\frac{m+2p}{p-1}}\right\},\ & \hbox{ if }N\neq\frac{m}{p-1}.
\end{array}
\right.
\end{equation*}
It follows from \eqref{3.34}, \eqref{3.35}, \eqref{3.36}, \eqref{2.8} and \eqref{3.21} that
\begin{equation}\label{4.47}
\begin{split}
\innt_{\Omega^c}u_0(x)\tilde{\phi}(0,x)dx&\geq\innt_{1<|x|<R}u_0(x)\Psi(x)\varpi^{\varepsilon}\left(\frac{|x|}{R}\right)dx
\geq\frac{\Theta(N-2)}{a}\innt_{1<|x|<R}|x|^{\mu}dx\\
&=\frac{\omega_N\Theta(N-2)}{a}\innt_1^Rr^{\mu+N-1}dr
=\frac{\omega_N\Theta(N-2)}{a(\mu+N)}\left(R^{\mu+N}-1\right),
\end{split}\end{equation}
where $\omega_N$ denotes the surface area of the unit sphere. Therefore, it holds that
\begin{equation*}
\Theta\leq
\left\{
\begin{array}{ll}
\ds \frac{\mathcal{K}_1\left(K_1T^{1-\frac{p}{p-1}}\ln(2R)+K_5TR^{N-\frac{m+2p}{p-1}}\right)}{R^{\mu+N}-1},\ & \hbox{ if }N=\frac{m}{p-1};\\
\ds \frac{\mathcal{K}_1\left\{K_2T^{1-\frac{p}{p-1}}\left[(2R)^{N-\frac{m}{p-1}}-1\right]+K_5TR^{N-\frac{m+2p}{p-1}}\right\}}{R^{\mu+N}-1},\ & \hbox{ if }N\neq\frac{m}{p-1},
\end{array}
\right.
\end{equation*}
where $\mathcal{K}_1=\frac{a(p-1)(\mu+N)}{p\omega_N(N-2)}\left(\frac{p}{2}\right)^{-\frac{1}{p-1}}$.
Setting $T=R^2$, we have
\begin{equation}\label{4.48}
\Theta\leq
\left\{
\begin{array}{ll}
\ds \frac{\mathcal{K}_1\left(K_1R^{-\mu-N-\frac{2}{p-1}}\ln(2R)+K_5R^{-\mu-\frac{m+2}{p-1}}\right)}{1-R^{-\mu-N}},\ & \hbox{ if }N=\frac{m}{p-1};\\
\ds \frac{\mathcal{K}_1\left[K_2\left(2^{N-\frac{m}{p-1}}R^{-\mu-\frac{m+2}{p-1}}-R^{-\mu-N-\frac{2}{p-1}}\right)+K_5R^{-\mu-\frac{m+2}{p-1}}\right]}{1-R^{-\mu-N}},\ & \hbox{ if }N\neq\frac{m}{p-1}.
\end{array}
\right.
\end{equation}
Since $\mu\geq0$, letting $R\rightarrow\infty$ in \eqref{4.48} yields $\Theta\leq0$, which contradicts $\Theta>0$.

{\bf Part 2: Proof of nonexistence of global weak solutions to \eqref{1.3}.} Arguing by contradiction, we assume that $u\in L^p_{\rm loc}([0,\infty)\times\overline{\Omega^c})$ is a global weak solution to \eqref{1.3}. Similar to \eqref{4.49}, we infer from Definition \ref{weak solution3} and Lemma \ref{yinlishiliu} that
\begin{equation*}\begin{split}
&~\innt_\Gamma g\tilde{\phi} d\sigma dt+\innt_{\Omega^c}u_1(x)\tilde{\phi}(0,x)dx-\innt_{\Omega^c}u_0(x)\tilde{\phi}_t(0,x)dx\\
\leq&~\frac{p-1}{p}\left(\frac{p}{2}\right)^{-\frac{1}{p-1}}\left(\innt_Q|x|^{-\frac{m}{p-1}}\tilde{\phi}^{-\frac{1}{p-1}}|\tilde{\phi}_{tt}|^{\frac{p}{p-1}}dxdt
+\innt_Q|x|^{-\frac{m}{p-1}}\tilde{\phi}^{-\frac{1}{p-1}}|\Delta\tilde{\phi}|^{\frac{p}{p-1}}dxdt\right),
\end{split}\end{equation*}
which, along with $g\geq0$, $u_1(x)\geq0$, $\tilde{\phi}(0,x)\geq0$, $\tilde{\phi}_t(0,x)=-\alpha T^{-1}\tilde{\phi}(0,x)$ and Lemma \ref{yinlishiqi}, yields
\begin{equation*}
\begin{split}
&~\alpha T^{-1}\innt_{\Omega^c}u_0(x)\tilde{\phi}(0,x)dx\\
\leq&
\left\{
\begin{array}{ll}
\ds \frac{p-1}{p}\left(\frac{p}{2}\right)^{-\frac{1}{p-1}}\left(K_3T^{1-\frac{2p}{p-1}}\ln(2R)+K_5TR^{N-\frac{m+2p}{p-1}}\right),\ & \hbox{ if }N=\frac{m}{p-1};\\
\ds \frac{p-1}{p}\left(\frac{p}{2}\right)^{-\frac{1}{p-1}}\left\{K_4T^{1-\frac{2p}{p-1}}\left[(2R)^{N-\frac{m}{p-1}}-1\right]+K_5TR^{N-\frac{m+2p}{p-1}}\right\},\ & \hbox{ if }N\neq\frac{m}{p-1}.
\end{array}
\right.
\end{split}\end{equation*}
Using \eqref{4.47}, one has
\begin{equation*}
\Theta\leq
\left\{
\begin{array}{ll}
\ds \frac{\mathcal{K}_2\left(K_3T^{2-\frac{2p}{p-1}}\ln(2R)+K_5T^2R^{N-\frac{m+2p}{p-1}}\right)}{R^{\mu+N}-1},\ & \hbox{ if }N=\frac{m}{p-1};\\
\ds \frac{\mathcal{K}_2\left\{K_4T^{2-\frac{2p}{p-1}}\left[(2R)^{N-\frac{m}{p-1}}-1\right]+K_5T^2R^{N-\frac{m+2p}{p-1}}\right\}}{R^{\mu+N}-1},\ & \hbox{ if }N\neq\frac{m}{p-1},
\end{array}
\right.
\end{equation*}
where $\mathcal{K}_2=\frac{a(p-1)(\mu+N)}{\alpha p\omega_N(N-2)}\left(\frac{p}{2}\right)^{-\frac{1}{p-1}}$.
Setting $T=R$, we reach
\begin{equation}\label{4.50}
\Theta\leq
\left\{
\begin{array}{ll}
\ds \frac{\mathcal{K}_2\left(K_3R^{-\mu-N-\frac{2}{p-1}}\ln(2R)+K_5R^{-\mu-\frac{m+2}{p-1}}\right)}{1-R^{-\mu-N}},\ & \hbox{ if }N=\frac{m}{p-1};\\
\ds \frac{\mathcal{K}_2\left[K_4\left(2^{N-\frac{m}{p-1}}R^{-\mu-\frac{m+2}{p-1}}-R^{-\mu-N-\frac{2}{p-1}}\right)+K_5R^{-\mu-\frac{m+2}{p-1}}\right]}{1-R^{-\mu-N}},\ & \hbox{ if }N\neq\frac{m}{p-1}.
\end{array}
\right.
\end{equation}
Since $\mu\geq0$, letting $R\rightarrow\infty$ in \eqref{4.50} yields $\Theta\leq0$, which contradicts $\Theta>0$.

{\bf Part 3: Proof of nonexistence of global weak solutions to \eqref{1.4}.}  Arguing by contradiction, we assume that $u\in L^p_{\rm loc}([0,\infty)\times\overline{\Omega^c})$ is a global weak solution to \eqref{1.4}. Similar to \eqref{4.51}, we obtain from Definition \ref{weak solution4} and Lemma \ref{yinlishiliu} that
\begin{equation*}\begin{split}
&~\innt_\Gamma g\tilde{\phi} d\sigma dt
+\innt_{\Omega^c}(u_0(x)+u_1(x))\tilde{\phi}(0,x)dx-\innt_{\Omega^c}u_0(x)\tilde{\phi}_t(0,x)dx\\
\leq&~\frac{p-1}{p}\left(\frac{p}{3}\right)^{-\frac{1}{p-1}}\left(\innt_Q|x|^{-\frac{m}{p-1}}\tilde{\phi}^{-\frac{1}{p-1}}|\tilde{\phi}_{tt}|^{\frac{p}{p-1}}dxdt
+\innt_Q|x|^{-\frac{m}{p-1}}\tilde{\phi}^{-\frac{1}{p-1}}|\tilde{\phi}_t|^{\frac{p}{p-1}}dxdt\right.\\
&~~~~~~~~~~~~~~~~~~~~~~~~~~~~~~\left.+\innt_Q|x|^{-\frac{m}{p-1}}\tilde{\phi}^{-\frac{1}{p-1}}|\Delta\tilde{\phi}|^{\frac{p}{p-1}}dxdt\right),
\end{split}\end{equation*}
which, together with $g\geq0$, $u_0(x)\geq0$, $u_1(x)\geq0$, $\tilde{\phi}(0,x)\geq0$, $\tilde{\phi}_t(0,x)\leq0$ and Lemma \ref{yinlishiqi}, implies
\begin{equation*}
\begin{split}
&~\innt_{\Omega^c}u_0(x)\tilde{\phi}(0,x)dx\\
\leq&
\left\{
\begin{array}{ll}
\ds \frac{p-1}{p}\left(\frac{p}{3}\right)^{-\frac{1}{p-1}}\left(K_1T^{1-\frac{p}{p-1}}\ln(2R)\right.\\
\ds ~~~~~~~~~~~~~~~~~~~~~~~~~~~~\left.+K_3T^{1-\frac{2p}{p-1}}\ln(2R)+K_5TR^{N-\frac{m+2p}{p-1}}\right),\ & \hbox{ if }N=\frac{m}{p-1};\\
\ds \frac{p-1}{p}\left(\frac{p}{3}\right)^{-\frac{1}{p-1}}\left\{K_2T^{1-\frac{p}{p-1}}\left[(2R)^{N-\frac{m}{p-1}}-1\right]\right.\\
\ds ~~~~~~~~~~~~~~~~~~~~~~~~~~~~\left.+K_4T^{1-\frac{2p}{p-1}}\left[(2R)^{N-\frac{m}{p-1}}-1\right]
+K_5TR^{N-\frac{m+2p}{p-1}}\right\},\ & \hbox{ if }N\neq\frac{m}{p-1}.
\end{array}
\right.
\end{split}\end{equation*}
Noting that \eqref{4.47}, we arrive at
\begin{equation*}
\Theta\leq
\left\{
\begin{array}{ll}
\ds \frac{\mathcal{K}_3\left[\left(K_1T^{1-\frac{p}{p-1}}+K_3T^{1-\frac{2p}{p-1}}\right)\ln(2R)+K_5TR^{N-\frac{m+2p}{p-1}}\right]}{R^{\mu+N}-1},\ & \hbox{ if }N=\frac{m}{p-1};\\
\ds \frac{\mathcal{K}_3\left\{\left(K_2T^{1-\frac{p}{p-1}}+K_4T^{1-\frac{2p}{p-1}}\right)\left[(2R)^{N-\frac{m}{p-1}}-1\right]
+K_5TR^{N-\frac{m+2p}{p-1}}\right\}}{R^{\mu+N}-1},\ & \hbox{ if }N\neq\frac{m}{p-1},
\end{array}
\right.
\end{equation*}
where $\mathcal{K}_3=\frac{a(p-1)(\mu+N)}{p\omega_N(N-2)}\left(\frac{p}{3}\right)^{-\frac{1}{p-1}}$.
Setting $T=R^2$, we have
\begin{equation}\label{4.52}
\Theta\leq
\left\{
\begin{array}{ll}
\ds \frac{\mathcal{K}_3K_1R^{-\mu-N-\frac{2}{p-1}}\ln(2R)}{1-R^{-\mu-N}}+\frac{\mathcal{K}_3K_3R^{-\mu-N-\frac{2p+2}{p-1}}\ln(2R)}{1-R^{-\mu-N}}\\
\ds +\frac{\mathcal{K}_3K_5R^{-\mu-\frac{m+2}{p-1}}}{1-R^{-\mu-N}},\ & \hbox{ if }N=\frac{m}{p-1};\\
\vspace{0.01in}\\
\ds \frac{\mathcal{K}_3K_2\left(2^{N-\frac{m}{p-1}}R^{-\mu-\frac{m+2}{p-1}}-R^{-\mu-N-\frac{2}{p-1}}\right)}{1-R^{-\mu-N}}\\
\ds +\frac{\mathcal{K}_3K_4\left(2^{N-\frac{m}{p-1}}R^{-\mu-\frac{2p+m+2}{p-1}}-R^{-\mu-N-\frac{2p+2}{p-1}}\right)}{1-R^{-\mu-N}}
+\frac{\mathcal{K}_3K_5R^{-\mu-\frac{m+2}{p-1}}}{1-R^{-\mu-N}},\ & \hbox{ if }N\neq\frac{m}{p-1}.
\end{array}
\right.
\end{equation}
Since $\mu\geq0$, letting $R\rightarrow\infty$ in \eqref{4.52} yields $\Theta\leq0$, which contradicts $\Theta>0$.

\subsection{Proof of Theorem \ref{dingliliu}}
In this subsection, we prove Theorem \ref{dingliliu}. The proof is divided into two parts.

{\bf Part 1: Proof of $(i)$.} Arguing by contradiction, we assume that $u\in L^p_{\rm loc}([0,\infty)\times\overline{\Omega^c})$ is a global weak solution to \eqref{1.2} or \eqref{1.3} or \eqref{1.4}. By applying the same technique as in the proof of Theorem \ref{dingliwu}, we obtain \eqref{4.48} or \eqref{4.50} or \eqref{4.52}. Since $1<p<1-\frac{m+2}{\mu}$, letting $R\rightarrow\infty$ in \eqref{4.48} or \eqref{4.50} or \eqref{4.52} yields $\Theta\leq0$, which contradicts $\Theta>0$.

{\bf Part 2: Proof of $(ii)$.} By $2-N<\mu<0$ and $p\geq1-\frac{m+2}{\mu}$, one has $p>\frac{N+m}{N-2}$. From the proof of Part 4 of Theorem \ref{dinglier}, the function
\begin{equation*}
u(x)=\left[\frac{m+2}{p-1}\left(N-\frac{m+2p}{p-1}\right)\right]^{\frac{1}{p-1}}|x|^{-\frac{m+2}{p-1}},\ \ \ x\in\Omega^c
\end{equation*}
is a positive solution to \eqref{1.1} with
$g\equiv\left[\frac{m+2}{p-1}\left(N-\frac{m+2p}{p-1}\right)\right]^{\frac{1}{p-1}}
\left(\frac{m+2}{p-1}+a\right)>0$.

According to $p\geq1-\frac{m+2}{\mu}$, we have $-\mu\geq\frac{m+2}{p-1}$. Then it follows from \eqref{2.13} that
\begin{equation*}
u(x)
\geq\left[\frac{m+2}{p-1}\left(N-\frac{m+2p}{p-1}\right)\right]^{\frac{1}{p-1}}|x|^{\mu}
\geq\Theta|x|^{\mu}.
\end{equation*}
Let $u(t,x)=u(x)$. Then $u(t,x)$ is a global positive solution to \eqref{1.2}, \eqref{1.3} and \eqref{1.4} with initial data $u_0=u(x)$ (and $u_1=0$ for \eqref{1.3} and \eqref{1.4}).

\subsection{Proof of Theorem \ref{dingliba}}
In this subsection, we prove Theorem \ref{dingliba}. The proof is divided into three parts.

{\bf Part 1: Proof of $(i)$.} Arguing by contradiction, we assume that $u\in L^p_{\rm loc}([0,\infty)\times\overline{\Omega^c})$ is a global weak solution to \eqref{1.2}. Since $p=1-\frac{m+2}{\mu}$ and $2-N<\mu<0$, one has $N\neq\frac{m}{p-1}$. By applying the same technique as in the proof of Part 1 of Theorem \ref{dingliwu}, we obtain
\begin{equation}\label{4.53}
\Theta\leq\frac{\mathcal{K}_1\left[K_2\left(2^{N+\frac{m\mu}{m+2}}-R^{\frac{2\mu}{m+2}-\mu-N}\right)+K_5\right]}{1-R^{-\mu-N}}.
\end{equation}
Letting $R\rightarrow\infty$ in \eqref{4.53} yields $\Theta\leq\mathcal{K}_1\left(2^{N+\frac{m\mu}{m+2}}K_2+K_5\right)$, which contradicts \eqref{2.15}.

{\bf Part 2: Proof of $(ii)$.} Arguing by contradiction, we assume that $u\in L^p_{\rm loc}([0,\infty)\times\overline{\Omega^c})$ is a global weak solution to \eqref{1.3}. Using the same technique as in the proof of Part 2 of Theorem \ref{dingliwu}, one has
\begin{equation}\label{4.55}
\Theta\leq\frac{\mathcal{K}_2\left[K_4\left(2^{N+\frac{m\mu}{m+2}}-R^{\frac{2\mu}{m+2}-\mu-N}\right)+K_5\right]}{1-R^{-\mu-N}}.
\end{equation}
Letting $R\rightarrow\infty$ in \eqref{4.55} yields $\Theta\leq\mathcal{K}_2\left(2^{N+\frac{m\mu}{m+2}}K_4+K_5\right)$, which contradicts \eqref{2.16}.

{\bf Part 3: Proof of $(iii)$.} Arguing by contradiction, we assume that $u\in L^p_{\rm loc}([0,\infty)\times\overline{\Omega^c})$ is a global weak solution to \eqref{1.4}. By applying the same technique as in the proof of Part 3 of Theorem \ref{dingliwu}, we arrive at
\begin{equation}\label{4.56}
\Theta\leq\frac{\mathcal{K}_3\left[K_2\left(2^{N+\frac{m\mu}{m+2}}-R^{\frac{2\mu}{m+2}-\mu-N}\right)
+K_4\left(2^{N+\frac{m\mu}{m+2}}R^{\frac{2\mu}{m+2}-2}-R^{\frac{4\mu}{m+2}-\mu-N-2}\right)+K_5\right]}{1-R^{-\mu-N}}.
\end{equation}
Letting $R\rightarrow\infty$ in \eqref{4.56} yields $\Theta\leq\mathcal{K}_3\left(2^{N+\frac{m\mu}{m+2}}K_2+K_5\right)$, which contradicts \eqref{2.17}.

\section*{Acknowledgements} This work was supported by the Natural Science Foundation of Henan Province (262300422634). The authors would like to express deep gratitude to Professor Zongming Guo for his very helpful suggestions.
\section*{Declarations}
\subsection*{Conflict of Interest}
The authors declare that they have no conflict of interest.
\subsection*{Ethical Approval}
This article does not involve ethics.
\subsection*{Data Availability}
No data was used for the research described in this article.


\end{document}